\documentclass[10pt,a4paper]{article}
\usepackage[textwidth=145mm,textheight=225mm]{geometry}
\usepackage{etoolbox}
\usepackage{amsmath,amssymb,amsthm}
\usepackage{aliascnt}
\usepackage[ruled,vlined,linesnumbered]{algorithm2e}
\usepackage{bm}
\usepackage{graphicx}
\usepackage{url}
\providecommand{\href}[2]{#2}
\providecommand{\texorpdfstring}[2]{#1}
\providecommand{\doi}[1]{\begingroup\urlstyle{rm}\url{https://doi.org/#1}\endgroup}
\usepackage{enumitem}
\usepackage{cleveref}
\usepackage{booktabs}
\usepackage{multirow}
\usepackage{float}
\usepackage{color}
\definecolor{brown}{rgb}{0,0,0}
\definecolor{purple}{rgb}{0,0,0}
\definecolor{revisiongreen}{rgb}{0,0,0}
\definecolor{revisionbrown}{rgb}{0,0,0}
\AtBeginEnvironment{table}{\setlength{\tabcolsep}{2.8pt}\renewcommand{\arraystretch}{1.08}}
\DontPrintSemicolon
\SetKw{Continue}{continue}
\SetKw{Break}{break}
\SetKw{Return}{return}
\SetKwInput{KwParams}{Parameters}
\SetKwInput{AlignedKwIn}{\hspace*{-\algomargin}Input}
\SetKwComment{AlgComment}{\(\triangleright\)\ }{}

\newtheorem{theorem}{Theorem}[section]
\newtheorem{assumption}[theorem]{Assumption}
\newaliascnt{lemma}{theorem}
\newtheorem{lemma}[lemma]{Lemma}
\aliascntresetthe{lemma}
\newaliascnt{proposition}{theorem}
\newtheorem{proposition}[proposition]{Proposition}
\aliascntresetthe{proposition}
\newaliascnt{corollary}{theorem}
\newtheorem{corollary}[corollary]{Corollary}
\aliascntresetthe{corollary}
\theoremstyle{definition}
\newaliascnt{definition}{theorem}
\newtheorem{definition}[definition]{Definition}
\aliascntresetthe{definition}
\theoremstyle{plain}

\crefname{definition}{Definition}{Definitions}
\Crefname{assumption}{Assumption}{Assumptions}
\Crefname{definition}{Definition}{Definitions}
\crefname{lemma}{Lemma}{Lemmas}
\Crefname{lemma}{Lemma}{Lemmas}
\crefname{proposition}{Proposition}{Propositions}
\Crefname{proposition}{Proposition}{Propositions}
\crefname{corollary}{Corollary}{Corollaries}
\Crefname{corollary}{Corollary}{Corollaries}
\Crefname{theorem}{Theorem}{Theorems}
\Crefname{remark}{Remark}{Remarks}

\newcommand{\argmin}{\arg\min}
\title{Hybrid Active-Set Proximal Algorithms for Computing \(d\)-Stationary Points of Structured Nonsmooth Fractional Programs}
\date{}

\usepackage{longtable}
\author{Shuyan Ge\thanks{School of Data Science, Fudan University, Shanghai, China. Email: \texttt{syge24@m.fudan.edu.cn}.}
\and Rujun Jiang\thanks{School of Data Science, Fudan University, Shanghai, China. Email: \texttt{rjjiang@fudan.edu.cn}.}
\and Zhongming Wu\thanks{School of Management Science and Engineering, Nanjing University of Information Science and Technology, Nanjing, China. Email: \texttt{wuzm@nuist.edu.cn}.}}
\begin{document}
\maketitle

\begin{abstract}

We study constrained nonsmooth fractional programs whose
denominator is the pointwise maximum of finitely many
continuously differentiable weakly convex functions.
We propose a hybrid active-set proximal algorithm (HAPA) that
seeks a descent step by solving proximal subproblems indexed by
the enlarged active set of the denominator. When no descent step is taken,
HAPA uses the computed subproblem solutions to check
approximate \(d\)-stationarity of the current iterate.
We also develop an adaptive inexact inertial extension that
combines inexact surrogate solves, backtracking,
and inertial extrapolation.
For both algorithms, we establish outer-iteration complexity bounds and show
that all accumulation points of a subsequence of iterates are \(d\)-stationary.
Numerical experiments are conducted to demonstrate the efficiency of the proposed
algorithms.
\end{abstract}

\section{Introduction}
\label{sec:introduction}

In this paper, we consider the constrained nonsmooth
fractional program:
\begin{equation}
\label{eq:main_problem}
    \min_{x\in S\cap\Omega}\quad
    \frac{f(x)+h(x)}{g(x)},
    \qquad
    g(x):=\max_{j\in J}g_j(x),
\end{equation}
where \(f:\mathbb R^n\to\mathbb R\) is \(L_f\)-smooth,
\(h:\mathbb R^n\to\mathbb R\) {
is finite-valued, convex, and possibly nonsmooth%
}, \(S\subseteq\mathbb R^n\) is a nonempty closed convex set and $S\cap \Omega\ne \emptyset$ with $\Omega:=\{x\in\mathbb R^n:g(x)>0\}$.
The index set \(J\) is nonempty and finite, and each
\(g_j:\mathbb R^n\to\mathbb R\) is continuously differentiable and
\(\rho_g\)-weakly convex for a common modulus \(\rho_g\ge0\).
Throughout, we set \(\psi:=h+I_S\), where \(I_S\) is the indicator of \(S\), and use the
extended objective convention
\[
\Phi(x):=
\begin{cases}
\dfrac{f(x)+h(x)}{g(x)}, & x\in S\cap \Omega,\\[1ex]
+\infty, & x\notin S\cap \Omega.
\end{cases}
\]
We denote by
\(
    \Phi^\star:=\inf_{x\in \mathbb R^n}\Phi(x)
\)
the optimal value.

Fractional optimization models arise in a wide range of applications, including energy-efficiency optimization
\cite{shenyu2018QTPAa,shenyu2018QTPAb}, risk-to-return portfolio selection
\cite{BotDaoLi2022,BotLiTao2025}, and sparse recovery
\cite{ZengYuPong2021,ZhangLi2022,Yuan2023}.
For the finite-max denominator \(g\), a component
\(g_j\) is active at \(x\) if \(g_j(x)=g(x)\). The function \(g\) can be
nonsmooth when several components are active. A proximal step based on a
single active component can yield descent, whereas \(d\)-stationarity
requires an optimality condition for every active component. Checking
approximate \(d\)-stationarity over active and nearly active components may
therefore require solving multiple surrogate subproblems.

\subsection{Related Work}
\label{subsec:related_work_dca_fp}

Fractional programming methods include equivalent
reformulations and parametric approaches.
The Charnes--Cooper transformation converts linear
fractional programs into linear programs, while Dinkelbach's method solves
a sequence of subtractive problems
\cite{CharnesCooper1962,Dinkelbach1967}. Schaible's duality theory gives
a convex-analytic view of these approaches \cite{Schaible1976}.
Shen and Yu
\cite{shenyu2018QTPAa,shenyu2018QTPAb} developed quadratic and Lagrangian-dual
transforms.
At an iterate \(x_k\), the Dinkelbach parameter \(\theta_k=\Phi(x_k)\)
defines the subtractive objective \(f+\psi-\theta_k g\).
Exact subtractive solves can be costly.
Cui and Pang \cite[Section~7.2.4]{CuiPang2021} discuss the
use of surrogate subproblems within Dinkelbach's algorithm.

Recent work has focused on first-order methods for structured fractional
problems. Proximal-gradient methods for smooth denominators
\cite{Bot2017PGA} have led to proximal-gradient-subgradient and extrapolated
schemes for nonsmooth convex denominators
\cite{ZhangLi2022,LiShenZhangZhou2022}. Further developments include
extrapolated proximal-subgradient methods \cite{BotDaoLi2022}, proximal
extragradient steps \cite{HaoHeHou2025}, and variable metrics with inexact
proximal solves \cite{YangKongZhangHu2025}.
For smooth convex numerators and denominators, a proximal-gradient method
attains global optimality at its limit critical point
when the numerator is nonpositive at the initial point
\cite{LinCaiLaiLi2023}.
Other methods exploit block structure in sums of ratios \cite{BotDaoLi2023}
or solve scalar fractional subproblems by coordinate descent \cite{Yuan2023}.
For structured nonsmooth ratios, recent approaches use multiproximity
gradient steps \cite{ZhouZhangLi2024}, full splitting \cite{BotLiTao2025},
single-loop proximal-subgradient steps that decouple a linear operator
\cite{HanTaoXia2025}, and min--max reformulations with alternating
maximization proximal descent \cite{ZhouZhangLi2026MinMax}.
For finite-max denominators, an enhanced extrapolated
proximal-subgradient method establishes strong lifted stationarity of every
accumulation point \cite[Theorem~6.2(iii)]{BotDaoLi2022}.
For problem~\eqref{eq:main_problem} with a nonnegative numerator, strong
lifted stationarity coincides with \(d\)-stationarity of the quotient
\cite[Lemma~3.4]{BotDaoLi2022}.

For each fixed \(\theta\geq0\), the subtractive objective
\(f+\psi-\theta g\) admits a difference-of-convex (DC)
decomposition under our assumptions.
Its local models thus have a proximal DCA interpretation
\cite{LeThiPhamDinh2018}. Dinkelbach and DC formulations also yield
algorithms for sparse recovery with the squared \(\ell_1/\ell_2\) ratio
\cite{JiaPraterBennetteShenTripp2025}.
Positive-denominator quotients fit a composite quasi-DC framework with
exact surrogate solves and an Armijo line search \cite{PangPeng2025}.
Recent DC advances and open issues are reviewed in \cite{LeThiPhamDinh2024}.
Related developments include extrapolated proximal DC schemes
\cite{LuZhouSun2019}, nonmonotone and randomized variants \cite{LuZhou2019},
and linear convergence under error bounds \cite{DongTao2021,TaoLi2023}.
Lu et al. \cite[Section~2]{LuZhouSun2019}
formulate approximate \(d\)-stationarity using enlarged active sets and
derive bounds on proximal displacements.
For additive nonsmooth nonconvex objectives, inertial forward--backward
methods also allow implementable inexactness criteria
\cite{BonettiniOchsPratoRebegoldi2023}.

For a directionally differentiable objective on a convex feasible set,
\(d\)-stationarity requires a nonnegative directional derivative in every
feasible direction. For nonsmooth DC programs, this notion was distinguished
from weaker stationarity conditions in \cite{PangRazaviyaynAlvarado2017}.
When the subtracted convex component is a finite maximum, its
characterization requires a convex optimality condition for every active
component. In DC learning, \(d\)-stationarity also has links to optimality
and sparsity \cite{AhnPangXin2017}.
Checking all active components can be expensive. Hybrid methods reduce
this cost by first seeking approximate criticality and invoking enlarged-active-set
verification only when needed \cite{SunWu2024}.
Perturbation and randomized screening provide other ways to reduce
active-index work \cite{FengYuan2026,Niu2026RADCA}.
Extensions beyond finite maxima allow continuous convex subtracted
components and two nonsmooth DC components \cite{LeThiHuynhPhamDinh2026}.

\subsection{Contributions}
\label{subsec:our_contribution}

For problem~\eqref{eq:main_problem}, our main contributions are summarized as follows.

\begin{enumerate}[label=(\roman*)]
\item We introduce two notions of approximate
\(d\)-stationarity for the fractional objective \(\Phi\), based on surrogate
gaps and proximal residuals. We derive a bound on the proximal residual from
the surrogate-gap condition.

\item We propose a hybrid active-set proximal algorithm (HAPA). HAPA searches
an enlarged active set and accepts the first subproblem minimizer that satisfies
the descent condition. If no such step is found, it uses the computed subproblem
solutions to check approximate \(d\)-stationarity.
We further develop an adaptive inexact inertial extension of HAPA, called AI$^2$HAPA.

\item Under suitable assumptions, both algorithms compute approximate
\(d\)-stationary points within \(\mathcal O(\epsilon^{-1})\) outer iterations
using the surrogate-gap stopping criterion with tolerance \(\epsilon>0\).
With the proximal-residual stopping criterion and tolerance \(\rho>0\),
the bound is \(\mathcal O(\rho^{-2})\). For infinite runs with \(\epsilon=0\),
we identify a subsequence of iterates whose accumulation points are all
\(d\)-stationary.
\end{enumerate}

The remainder of this paper is organized as follows. Section~\ref{sec:problem_formulation} states the standing
assumptions and presents characterizations of exact and approximate \(d\)-stationarity.
Section~\ref{sec:algorithms} presents the proposed algorithms.
Section~\ref{sec:aii-hapa} provides a unified analysis of iteration complexity
and subsequential \(d\)-stationarity for both algorithms.
Section~\ref{sec:numerical_experiments} reports the numerical experiments,
and Section~\ref{sec:conclusion} concludes the paper.

\section{\texorpdfstring{Assumptions and
\(d\)-Stationarity}{Assumptions and d-Stationarity}}
\label{sec:problem_formulation}

We denote by \(\mathbb R^n\) the \(n\)-dimensional Euclidean space, equipped
with the standard inner product \(\langle\cdot,\cdot\rangle\) and its induced
norm \(\|\cdot\|\).  We set
\(\mathbb N:=\{0,1,2,\ldots\}\) and
\([a]_+:=\max\{a,0\}\) for \(a\in\mathbb R\).  For a finite set \(A\),
\(|A|\) denotes its cardinality. For an extended-real-valued function
\(\varphi:\mathbb R^n\to\mathbb R\cup\{+\infty\}\), its effective domain is
\(\operatorname{dom}\varphi:=\{x\in\mathbb R^n:
\varphi(x)<+\infty\}\).
For \(\bar x\in\operatorname{dom}\varphi\), the Fr\'echet subdifferential of
\(\varphi\) at \(\bar x\) is
\[
    \widehat\partial\varphi(\bar x)
    :=
    \left\{
        v\in\mathbb R^n:
        \liminf_{\substack{x\to\bar x\\x\ne\bar x}}
        \frac{
            \varphi(x)-\varphi(\bar x)-\langle v,x-\bar x\rangle
        }{
            \|x-\bar x\|
        }
        \ge0
    \right\}.
\]
For a proper, closed, and convex function \(\varphi\),
\(\partial\varphi\) denotes its convex subdifferential.
For a nonempty
closed convex set \(C\), \(I_C\), \(N_C\), and
\(\Pi_C\) denote its indicator function, normal cone, and Euclidean
projection, respectively.
For a proper closed convex function \(\varphi\), we use the convention
\(\operatorname{prox}_{\varphi}(u):=
\operatorname*{argmin}_{z\in\mathbb R^n}
\{\varphi(z)+\frac12\|z-u\|^2\}\).
For \(\bar x\in\operatorname{dom}\varphi\) and \(d\in\mathbb R^n\), the
one-sided directional derivative is
\(\varphi'(\bar x;d):=\lim_{t\downarrow0}
\frac{\varphi(\bar x+td)-\varphi(\bar x)}{t}\),
whenever the limit exists.  Finally, for \(x\in\mathbb R^n\) and
\(\eta\ge0\), we set
\(\mathcal J(x):=\{j\in J:g_j(x)=g(x)\}\) and
\(\mathcal J_\eta(x):=\{j\in J:g_j(x)\ge g(x)-\eta\}\).

{In the following, we state the standing assumptions and
introduce indexwise proximal surrogates and associated
proximal mappings and residual.
We then establish
exact and approximate \(d\)-stationarity characterizations.}

\begin{assumption}
\label{ass:basic}

The following conditions hold.
\begin{enumerate}[label=(\roman*),ref=(\roman*)]
    \item \label{ass:basic:positive}\label{ass:basic:nonnegative}
    \(g(x)\ge0\) and
    \(f(x)+h(x)\ge0\) for all \(x\in S\).

    \item \label{ass:basic:separation}
    {\color{black}The initial point \(x_0\) belongs to \(S\cap\Omega\), and the initial sublevel set
    \(\mathcal L(x_0):=\{x\in S\cap\Omega:\Phi(x)\le\Phi(x_0)\}\) is compact.}
\end{enumerate}

\end{assumption}

{
The sign conditions in
Assumption~\ref{ass:basic}\ref{ass:basic:positive} are standard in
structured single-ratio optimization
\cite{ZhangLi2022,LiShenZhangZhou2022,BotDaoLi2022}.
Assumption~\ref{ass:basic}\ref{ass:basic:separation}
requires the initial sublevel set to be both bounded and closed.
Boundedness is automatic when \(S\) is bounded.
If \(f+h\) and \(g\) have no common zero in \(S\), then the initial
sublevel set \(\mathcal L(x_0)\) is closed.
For a sufficient condition on \(x_0\) ensuring
closedness in the presence of common zeros, see
\cite[Proposition~6]{ZhouZhangLi2026MinMax}.

For \(x\in\mathbb R^n\) and \(\theta\ge0\), define
\(P(x,\theta):=f(x)+\psi(x)-\theta g(x)\) and set \(\theta_0:=\Phi(x_0)\).  By the definition of \(P\),
for every \(x,y\in S\cap\Omega\), we have
\begin{equation}
\label{eq:parametric_identity}
    P(x,\Phi(y))
    =
    g(x)\bigl(\Phi(x)-\Phi(y)\bigr).
\end{equation}
Taking \(y=x_0\) in \eqref{eq:parametric_identity} gives
\(\mathcal L(x_0)=\{x\in S\cap\Omega:P(x,\theta_0)\le0\}\).
The following lemma establishes uniform bounds
for \(g\) on \(\mathcal L(x_0)\).
}

{
\begin{lemma}
\label{lem:denominator-separation}
{\color{black}Under Assumption~\ref{ass:basic}, we have
\begin{equation}
\label{eq:level_set_denominator_bound}
    0<\delta:=\min_{z\in\mathcal L(x_0)}g(z)
    \le\bar g:=\max_{z\in\mathcal L(x_0)}g(z)<+\infty.
\end{equation}
If \(x\in\mathcal L(x_0)\), \(y\in S\), and \(P(y,\Phi(x))<0\),
then \(y\in\mathcal L(x_0)\) and \(g(y)\ge\delta\).}
\end{lemma}
}

\begin{proof}
{\color{black}
By Assumption~\ref{ass:basic}\ref{ass:basic:separation},
\(\mathcal L(x_0)\) is a nonempty compact subset of \(\Omega\).
Since \(g\) is continuous and positive on this set,
\eqref{eq:level_set_denominator_bound} follows.

Let \(x\in\mathcal L(x_0)\) and \(y\in S\) satisfy
\(P(y,\Phi(x))<0\). If \(g(y)=0\),
Assumption~\ref{ass:basic}\ref{ass:basic:positive} implies
\(P(y,\Phi(x))=f(y)+h(y)\ge0\), a contradiction.
Since \(g\) is nonnegative on \(S\), we have \(g(y)>0\).
By \eqref{eq:parametric_identity}, we obtain
\[
 \Phi(y)=\Phi(x)+\frac{P(y,\Phi(x))}{g(y)}
 <\Phi(x)\le\theta_0.
\]
Hence \(y\in\mathcal L(x_0)\), and
\eqref{eq:level_set_denominator_bound} implies \(g(y)\ge\delta\).
}
\end{proof}

For \(\tau>0\), \(x\in S\), \(\theta\ge0\),
and \(j\in J\), define the proximal surrogate by
\[
\begin{aligned}
Q_j^\tau(z;x,\theta)
&:=
f(x)+\langle\nabla f(x),z-x\rangle
+\frac{\tau}{2}\|z-x\|^2+\psi(z)
\\
&\quad
-\theta\left(g_j(x)+\langle\nabla g_j(x),z-x\rangle\right),
\qquad z\in\mathbb R^n.
\end{aligned}
\]
Since \(\psi\) is proper, closed, and convex,
\(Q_j^\tau(\cdot;x,\theta)\) is proper, closed, and
\(\tau\)-strongly convex, so it has a unique minimizer.
For \(\tau>0\) and \(x\in S\cap\Omega\), define the proximal map
\(T_{j,\tau}\) and the active-index proximal residual \(\mathcal R_\tau\) by
\begin{equation}
\label{eq:index_proximal_mappings_and_residual}
\begin{aligned}
T_{j,\tau}(x)
&:=
    \operatorname*{argmin}_{z\in\mathbb R^n}
Q_j^\tau(z;x,\Phi(x))\\
&=
\operatorname{prox}_{\psi/\tau}
\left(
x-\frac{1}{\tau}
\bigl(\nabla f(x)-\Phi(x)\nabla g_j(x)\bigr)
\right),\\
\mathcal R_\tau(x)
&:=\tau\max_{j\in\mathcal J(x)}\|x-T_{j,\tau}(x)\|.
\end{aligned}
\end{equation}

\subsection{\texorpdfstring{Exact
\(d\)-Stationarity}{Exact d-Stationarity}}

The following proposition provides equivalent characterizations of
\(d\)-stationarity for problem~\eqref{eq:main_problem}.

\begin{proposition}
\label{prop:exact_stationarity_characterization}
{
Let \(\bar x\in S\cap\Omega\) satisfy
\(\bar\theta:=\Phi(\bar x)\ge0\), and let \(\tau>0\).
The following statements are equivalent.
}
\begin{enumerate}[label=(\roman*)]
    \item \(\bar x\) is a \(d\)-stationary point of \(\Phi\), that is,
    \(\Phi'(\bar x;x-\bar x)\ge0\) for every \(x\in S\).
    \item {\(\bar x\) is a Fr\'echet stationary point of  \(\Phi\), that is,
    \(0\in\widehat\partial\Phi(\bar x)\).}
    \item \(\bar x\) is a \(d\)-stationary point of
    \(P(\cdot,\bar\theta)\), that is,
    \(P'(\bar x,\bar\theta;x-\bar x)\ge0\) for every \(x\in S\).
    \item For every \(j\in\mathcal J(\bar x)\),
    \(0\in\nabla f(\bar x)+\partial h(\bar x)+N_S(\bar x)
    -\bar\theta\nabla g_j(\bar x)\).
    \item For every \(j\in\mathcal J(\bar x)\),
    \(Q_j^\tau(z;\bar x,\bar\theta)\ge0\) for all \(z\in\mathbb R^n\).
    \item \(\mathcal R_\tau(\bar x)=0\).
\end{enumerate}

\end{proposition}

\begin{proof}
{\color{black}
For \(x\in S\), set \(d=x-\bar x\).
Since \(S\) is convex and \(g\) is continuous with \(g(\bar x)>0\),
we have \(\bar x+td\in S\cap\Omega\) for all sufficiently small \(t>0\).
Taking directional derivatives in \eqref{eq:parametric_identity}
along this segment, we obtain
\[
P'(\bar x,\bar\theta;d)
=
\lim_{t\downarrow0}
g(\bar x+td)\frac{\Phi(\bar x+td)-\Phi(\bar x)}{t}
=
g(\bar x)\Phi'(\bar x;d).
\]
The equivalence of \textup{(i)} and \textup{(iii)}
follows from \(g(\bar x)>0\).
}

{\color{black}
The directional derivative of \(g\) satisfies
\(g'(\bar x;d)=\max_{j\in\mathcal J(\bar x)}
\langle\nabla g_j(\bar x),d\rangle\).
By the definition of \(P\), we have
\begin{equation}
\label{eq:subtractive_directional_derivative}
\begin{aligned}
 P'(\bar x,\bar\theta;d)
 &=\langle\nabla f(\bar x),d\rangle+\psi'(\bar x;d)
   -\bar\theta g'(\bar x;d)\\
 &=\min_{j\in\mathcal J(\bar x)}
 \left\{\langle\nabla f(\bar x)-\bar\theta\nabla g_j(\bar x),d\rangle
 +\psi'(\bar x;d)\right\}.
\end{aligned}
\end{equation}
The second equality uses \(\bar\theta\ge0\).
}
{\color{black}
For each \(j\in\mathcal J(\bar x)\), consider the convex function
\(z\mapsto\langle\nabla f(\bar x)-\bar\theta\nabla g_j(\bar x),
z-\bar x\rangle+\psi(z)\).
By \eqref{eq:subtractive_directional_derivative},
\textup{(iii)} holds if and only if \(\bar x\) minimizes each
of these convex functions.
The first-order optimality conditions are
\[
0\in\nabla f(\bar x)+\partial\psi(\bar x)
-\bar\theta\nabla g_j(\bar x),
\qquad \forall j\in\mathcal J(\bar x).
\]
Since \(\operatorname{dom}h=\mathbb R^n\), the subdifferential
sum rule \cite[Corollary~16.48(iii)]{BauschkeCombettes2017}
implies \(\partial\psi(\bar x)=\partial h(\bar x)+N_S(\bar x)\).
Hence \textup{(iii)} and \textup{(iv)} are equivalent.
}

{\color{black}
For \(j\in\mathcal J(\bar x)\), the inclusion in \textup{(iv)}
can be written as
\(0\in\partial Q_j^\tau(\cdot;\bar x,\bar\theta)(\bar x)\).
By convexity, \textup{(iv)} holds if and only if \(\bar x\) minimizes
\(Q_j^\tau(\cdot;\bar x,\bar\theta)\) for every
\(j\in\mathcal J(\bar x)\).
Since \(Q_j^\tau(\bar x;\bar x,\bar\theta)=0\) for every
\(j\in\mathcal J(\bar x)\), \textup{(iv)} and \textup{(v)}
are equivalent.
The unique minimizer of \(Q_j^\tau(\cdot;\bar x,\bar\theta)\)
is \(T_{j,\tau}(\bar x)\).
Hence \textup{(iv)} is also equivalent to
\(T_{j,\tau}(\bar x)=\bar x\) for every \(j\in\mathcal J(\bar x)\).
By \eqref{eq:index_proximal_mappings_and_residual},
these equalities hold if and only if \(\mathcal R_\tau(\bar x)=0\).
This proves
\(\textup{(iv)}\Longleftrightarrow\textup{(v)}\Longleftrightarrow\textup{(vi)}\).
}

It remains to prove \(\textup{(i)}\Longleftrightarrow\textup{(ii)}\).
Define \(q=(f+h)/g\) on \(\Omega\).
Since \(h\) is finite-valued and convex and \(g\) is a finite maximum
of \(C^1\) functions, \(q\) is locally Lipschitz and
directionally differentiable. Hence \(q\) is Hadamard
directionally differentiable \cite{Shapiro1990}, with
\[
 q'(\bar x;d)=\frac{1}{g(\bar x)}\left(
 \langle\nabla f(\bar x),d\rangle+h'(\bar x;d)
 -\bar\theta\max_{j\in\mathcal J(\bar x)}
 \langle\nabla g_j(\bar x),d\rangle\right).
\]
The directional derivative
\(q'(\bar x;\cdot)\) is continuous.
{\color{black}
If \textup{(ii)} holds, the definition of the Fr\'echet subdifferential implies
\[
 \Phi'(\bar x;x-\bar x)
 =\lim_{t\downarrow0}
 \frac{\Phi(\bar x+t(x-\bar x))-\Phi(\bar x)}{t}
 \ge0,\qquad x\in S,
\]
which proves \textup{(i)}.
}
{\color{black}
Conversely, suppose that \textup{(i)} holds.
Let \(\{x^\ell\}\subset S\cap\Omega\setminus\{\bar x\}\) converge to
\(\bar x\), and set \(t_\ell=\|x^\ell-\bar x\|\) and
\(d^\ell=(x^\ell-\bar x)/t_\ell\).
Choose a subsequence along which the quotients
\([\Phi(x^\ell)-\Phi(\bar x)]/t_\ell\) converge to their limit inferior.
Since \(\|d^\ell\|=1\), we may pass to a further subsequence such that
\(d^\ell\to d\).
}
By \textup{(i)} and positive homogeneity,
\(q'(\bar x;d^\ell)=t_\ell^{-1}q'(\bar x;x^\ell-\bar x)\ge0\).
The continuity of \(q'(\bar x;\cdot)\) therefore
gives \(q'(\bar x;d)\ge0\).
By the Hadamard directional differentiability of \(q\)
at \(\bar x\), we obtain
\[
 \frac{\Phi(x^\ell)-\Phi(\bar x)}{t_\ell}
 \longrightarrow q'(\bar x;d)\ge0.
\]
Infeasible points have value \(+\infty\), so
\(0\in\widehat\partial\Phi(\bar x)\). This proves
\(\textup{(i)}\Longleftrightarrow\textup{(ii)}\).
\end{proof}

\subsection{\texorpdfstring{Approximate \(d\)-Stationarity}{Approximate d-Stationarity}}

We introduce two notions of approximate \(d\)-stationarity
based on surrogate gaps and proximal residuals to formulate stopping criteria
for the proposed algorithms. We use the enlarged active set in the
surrogate-gap condition because indices active at an accumulation point
may be inactive at nearby points.

\begin{definition}[Approximate \(d\)-stationarity]
\label{def:surrogate_approx_dstationarity}
Let \(x\in S\cap\Omega\), \(\tau>0\), \(\epsilon\ge0\), and \(\eta\ge0\).
The point \(x\) is an
\((\epsilon,\eta,\tau)\)-surrogate-gap approximate \(d\)-stationary point
if it satisfies the surrogate-gap condition
\[
    Q_j^\tau(z;x,\Phi(x))
    \ge
    -\epsilon,
    \qquad
    \forall z\in\mathbb R^n,\quad
    \forall j\in\mathcal J_\eta(x).
\]
Here \(\epsilon\) is the surrogate-gap tolerance,
while \(\eta\) controls the enlargement of the active set.
For a residual tolerance \(\rho\ge0\), the point \(x\) is a
\((\rho,\tau)\)-proximal-residual approximate \(d\)-stationary point
if it satisfies the residual condition
$
    \mathcal R_\tau(x)\le\rho.
$
\end{definition}

The following proposition bounds the proximal residual
in terms of the surrogate-gap tolerance \(\epsilon\).

\begin{proposition}
\label{prop:surrogate_gap_controls_residual}
Suppose
Assumption~\ref{ass:basic}\ref{ass:basic:positive} holds.  Let \(x\in S\cap\Omega\),
\(\epsilon\ge0\), \(\eta\ge0\), and \(\tau>0\).  If \(x\) is an
\((\epsilon,\eta,\tau)\)-surrogate-gap approximate \(d\)-stationary point,
then
\begin{equation}
\label{eq:surrogate_gap_exact_residual_bound}
    \mathcal R_\tau(x)
    \le
    \sqrt{2\tau\epsilon}.
\end{equation}
Consequently, if \(\rho\ge0\) and \(\epsilon\le\rho^2/(2\tau)\), then \(x\) is a
\((\rho,\tau)\)-proximal-residual approximate \(d\)-stationary point.
The surrogate-gap condition with \(\epsilon=\eta=0\)
and the residual condition with \(\rho=0\) are each equivalent to exact
\(d\)-stationarity of \(\Phi\).
\end{proposition}

\begin{proof}
For \(j\in\mathcal J(x)\subseteq\mathcal J_\eta(x)\), let
\(z_j:=T_{j,\tau}(x)\). Since \(j\in\mathcal J(x)\), we have
\(g_j(x)=g(x)\) and hence \(Q_j^\tau(x;x,\Phi(x))=0\).
Since \(z_j\) minimizes the \(\tau\)-strongly
convex function \(Q_j^\tau(\cdot;x,\Phi(x))\), the surrogate-gap condition
in Definition~\ref{def:surrogate_approx_dstationarity} yields
\[
\begin{aligned}
    \frac{\tau}{2}\|x-z_j\|^2
    &\le
    Q_j^\tau(x;x,\Phi(x))
    -
    Q_j^\tau(z_j;x,\Phi(x))
    \le
    \epsilon.
\end{aligned}
\]
Thus \(\tau\|x-z_j\|\le\sqrt{2\tau\epsilon}\) for every
\(j\in\mathcal J(x)\).
Taking the maximum over \(j\in\mathcal J(x)\) and using
the definition of \(\mathcal R_\tau\) in
\eqref{eq:index_proximal_mappings_and_residual}, we obtain
\eqref{eq:surrogate_gap_exact_residual_bound}.
Since \(\mathcal J_0(x)=\mathcal J(x)\) and
\(\mathcal R_\tau(x)\ge0\), the surrogate-gap condition with
\(\epsilon=\eta=0\) and the residual condition with \(\rho=0\) reduce to
\textup{(v)} and \textup{(vi)} of \Cref{prop:exact_stationarity_characterization},
respectively.
Proposition~\ref{prop:exact_stationarity_characterization}
therefore implies that both conditions are equivalent to \(d\)-stationarity
of \(\Phi\).
\end{proof}

\section{Hybrid Active-Set Proximal Algorithms}
\label{sec:algorithms}
\label{sec:hapa}

In this section, we present HAPA and its adaptive inexact
inertial extension, AI$^2$HAPA. We then show that HAPA is a special case
of AI$^2$HAPA.

\subsection{HAPA}
\label{subsec:hapa-algorithm}

To justify the choice of a fixed \(\tau\) in HAPA, we first give a
sufficient condition for each proximal surrogate
\(Q_j^\tau(\cdot;x,\theta)\) to majorize the subtractive objective
\(P(\cdot,\theta)\).

{

\begin{lemma}
\label{lem:weak_convexity_majorization}
Let \(x\in S\), \(\theta\ge0\), and \(\tau>0\) satisfy
\(\tau\ge L_f+\theta\rho_g\). Then
\[
    P(z,\theta)\le Q_j^\tau(z;x,\theta),
    \qquad
    \forall z\in\mathbb R^n,\quad \forall j\in J.
\]
\end{lemma}

\begin{proof}
For any \(j\in J\) and \(z\in S\), we have
\(-\theta g(z)\le-\theta g_j(z)\) since \(\theta\ge0\) and
\(g(z)\ge g_j(z)\).
By the \(L_f\)-smoothness of \(f\), we obtain
\[
\begin{aligned}
P(z,\theta)
&= f(z)+\psi(z)-\theta g(z)\\
&\le f(x)+\langle\nabla f(x),z-x\rangle
    +\frac{L_f}{2}\|z-x\|^2+\psi(z)-\theta g_j(z)\\
&\le f(x)+\langle\nabla f(x),z-x\rangle+\psi(z)
    -\theta\bigl(g_j(x)+\langle\nabla g_j(x),z-x\rangle\bigr)
    +\frac{L_f+\theta\rho_g}{2}\|z-x\|^2\\
&\le Q_j^\tau(z;x,\theta).
\end{aligned}
\]
The second inequality follows from the
\(\rho_g\)-weak convexity of \(g_j\) and \(\theta\ge0\).
The last inequality uses \(\tau\ge L_f+\theta\rho_g\).
For \(z\notin S\), \(P(z,\theta)=Q_j^\tau(z;x,\theta)=+\infty\) because
\(\psi(z)=h(z)+I_S(z)=+\infty\).
\end{proof}
}

At outer iteration \(k\), let \(x_k\) denote the current
iterate and set \(\theta_k := \Phi(x_k)\).
Let \(\epsilon\ge0\) be the prescribed surrogate-gap
tolerance, and let \(\epsilon_k>0\) denote the tolerance
parameter at iteration \(k\).
We fix \(\tau>0\) satisfying
\(\tau\geq L_f+\theta_0\rho_g\).
HAPA scans the enlarged active set \(\mathcal J_\eta(x_k)\)
and, for each visited index \(j\), computes
\(z_{k,j}:=T_{j,\tau}(x_k)\) using the proximal map defined in
\eqref{eq:index_proximal_mappings_and_residual} and evaluates
\(\Delta_{k,j}:=-P(z_{k,j},\theta_k)\). Each outer iteration requires at most
\(\lvert\mathcal J_\eta(x_k)\rvert\leq\lvert J\rvert\) exact proximal evaluations.

When the descent condition \(\Delta_{k,j}>\epsilon_k\)
holds, we have \(P(z_{k,j},\theta_k)<0\).
For \(x_k\in\mathcal L(x_0)\),
Lemma~\ref{lem:denominator-separation} gives \(g(z_{k,j})\ge\delta>0\).
Hence, by \eqref{eq:parametric_identity}, we obtain
\(\Phi(z_{k,j})-\Phi(x_k)=-\Delta_{k,j}/g(z_{k,j})<0\).
At the first index \(j\) satisfying the descent condition,
HAPA sets \(x_{k+1}=z_{k,j}\) and ends the scan.
We call this a descent step.

If \(\Delta_{k,j}\leq\epsilon_k\) for every
\(j\in\mathcal J_\eta(x_k)\), HAPA chooses
\(\hat j_k\) to minimize \(Q_j^\tau(z_{k,j};x_k,\theta_k)\) over
\(j\in\mathcal J_\eta(x_k)\).
HAPA returns \(x_k\) if the stopping criterion
\(\Delta_{k,\hat j_k}\leq\epsilon\) is satisfied. Otherwise, it
takes a tolerance-reduction step
by setting \(x_{k+1}=z_{k,\hat j_k}\) and
\(\epsilon_{k+1}=\epsilon_k/\gamma_\epsilon\).
The tolerance-reduction step also satisfies
\(P(x_{k+1},\theta_k)=-\Delta_{k,\hat j_k}<-\epsilon\le0\).
Lemma~\ref{lem:denominator-separation} therefore ensures inductively that
\(x_k\in\mathcal L(x_0)\) and \(0\le\theta_k\le\theta_0\), so the fixed choice
\(\tau\ge L_f+\theta_0\rho_g\) guarantees the majorization bound in
Lemma~\ref{lem:weak_convexity_majorization} at every iteration.
By Lemma~\ref{lem:weak_convexity_majorization} and the
choice of \(\hat j_k\), the stopping criterion
\(\Delta_{k,\hat j_k}\leq\epsilon\) ensures that \(x_k\) satisfies the
surrogate-gap condition in Definition~\ref{def:surrogate_approx_dstationarity}.
Algorithm~\ref{alg:hapa} gives the complete procedure.

\begin{algorithm}[H]
\caption{Hybrid active-set proximal algorithm (HAPA)}
\label{alg:hapa}
\AlignedKwIn{\(x_0\in S\cap\Omega\), \(0\leq\epsilon<\epsilon_0\),
\(\eta>0\), \(\tau>0\) satisfying
\(\tau\ge L_f+\Phi(x_0)\rho_g\), and
\(\gamma_\epsilon>1\).}
\For{\(k=0,1,2,\ldots\)}{
    \(\theta_k\gets\Phi(x_k)\)\;
    \ForEach{\(j\in\mathcal J_\eta(x_k)\)}{
        Compute \(z_{k,j}\in\argmin_x Q_j^\tau(x;x_k,\theta_k)\) and set
        \(\Delta_{k,j}\gets -P(z_{k,j},\theta_k)\)\;
        \If{\(\Delta_{k,j}>\epsilon_k\)}{
            \(x_{k+1}\gets z_{k,j}\),
            \(\epsilon_{k+1}\gets\epsilon_k\)
            \AlgComment*[r]{Descent step}
            \textbf{continue the outer \(k\)-loop}\;
        }
    }
    Choose
        \(\hat j_k\in\argmin_{j\in\mathcal J_\eta(x_k)}
        Q_j^\tau(z_{k,j};x_k,\theta_k)\)\;
        \eIf{\(\Delta_{k,\hat j_k}\le\epsilon\)}{
            \Return{\(x_k\) as an
            \((\epsilon,\eta,\tau)\)-surrogate-gap approximate \(d\)-stationary
            point}\;
        }{
            \(x_{k+1}\gets z_{k,\hat j_k}\) and
            \(\epsilon_{k+1}\gets\epsilon_k/\gamma_\epsilon\)
            \AlgComment*[r]{Tolerance-reduction step}
        }
}
\end{algorithm}

\subsection{Adaptive Inexact Inertial HAPA}
\label{subsec:aii-algorithm}

AI$^2$HAPA extends HAPA by allowing inexact surrogate
solutions, incorporating inertial extrapolation, and selecting the
surrogate parameter by backtracking.
The inertial coefficient \(\beta\) is fixed
within each scan, while the surrogate parameter \(\tau\) is chosen
separately for each visited index by backtracking.
Let \(\epsilon_k>0\) denote the tolerance parameter at
iteration \(k\), and let \(v_k\in\mathbb R^n\) denote
the displacement used for inertial extrapolation.
For \(j\in J\), \(\tau>0\), and an inertial coefficient
\(\beta\in[0,\bar\beta]\) with \(\bar\beta\in[0,1)\), define
\begin{equation}
\label{eq:aii-inertial-model}
 Q_j^{\tau,\beta}(z;x_k,\theta_k)
 :=Q_j^\tau(z;x_k,\theta_k)
   -\tau\beta\langle v_k,z-x_k\rangle .
\end{equation}
The linear term \(-\tau\beta\langle v_k,z-x_k\rangle\)
shifts the center of the proximal quadratic from \(x_k\) to
\(x_k+\beta v_k\).
Let \(c\ge0\) be the inner accuracy parameter.
We assume that each call to the inner solver terminates after finitely
many steps and returns a point \(y\in S\) satisfying
\begin{equation}
\label{eq:aii-inexactness}
 Q_j^{\tau,\beta}(y;x_k,\theta_k)
 -\inf_{z\in\mathbb R^n}Q_j^{\tau,\beta}(z;x_k,\theta_k)
 \leq c\epsilon_k.
\end{equation}
When \(c=0\), the inner solver must return an exact minimizer.

Let \(\tau_{\min}>0\) be a lower bound on the
surrogate parameter \(\tau\).
For each index \(j\) visited in a scan,
we call \((\tau,y)\) an
\emph{admissible pair} if
\(\tau\geq\tau_{\min}\) and \(y\) satisfies both the inner accuracy
condition in \eqref{eq:aii-inexactness} and the majorization condition
\begin{equation}
\label{eq:aii-majorization-test}
 P(y,\theta_k)\leq Q_j^\tau(y;x_k,\theta_k).
\end{equation}
For \(\gamma_\tau>1\), the
\(\tau\)-backtracking loop considers the values
\(\tau_{\min},\gamma_\tau\tau_{\min},\gamma_\tau^2\tau_{\min},\ldots\) in order
and returns the first admissible pair \((\tau,y)\).

Inertial extrapolation may produce nonmonotone
objective values. We therefore introduce the merit value
\[
 \mathcal E_k:=\Phi(x_k)+\frac{\tau_{\min}\|v_k\|^2}{g(x_k)}.
\]
For \((y,w)\in S\times\mathbb R^n\)
and \(\beta\in[0,\bar\beta]\), define \(\mathcal A_k(y,w;\beta)\) by
\begin{equation}
\label{eq:aii-acceptance-functional}
 \mathcal A_k(y,w;\beta):=
 \begin{cases}
 \displaystyle \Phi(y)-\Phi(x_k)+\tau_{\min}
 \left(\frac{\|w\|^2}{g(y)}-\frac{\beta\|v_k\|^2}{g(x_k)}\right),
   & y\in S\cap\Omega,\\[1ex]
 +\infty, & y\in S\setminus\Omega.
 \end{cases}
\end{equation}
If \((y,w)\) satisfies the merit acceptance condition
\(\mathcal A_k(y,w;\beta)\leq0\), the update
\((x_{k+1},v_{k+1})=(y,w)\) yields \(\mathcal E_{k+1}\leq\mathcal E_k\).
The proposed displacement in the scan is
\(w=\mathcal V_k(y)\), where \(\mathcal V_k(y)\) equals \(y-x_k\) if
\(\bar\beta>0\) and \(0\) if \(\bar\beta=0\).

Let \(r=0,1,\ldots\) index the scans within outer
iteration \(k\).
In scan \(r\), we set
\(\beta=\bar\beta/\gamma_\tau^r\) and
\(m_{k,r}:=\tau_{\min}\beta^2\|v_k\|^2/2\).
We scan \(\mathcal J_\eta(x_k)\) in order and, for each visited index \(j\),
obtain an admissible pair
\((\tau_{k,j},y_{k,j})\) by \(\tau\)-backtracking and define
\(\Delta_{k,j}:=-P(y_{k,j},\theta_k)\).
AI$^2$HAPA sets \(x_{k+1}=y_{k,j}\) and ends the scan
at the first index \(j\) for which the descent condition
\(\Delta_{k,j}>\epsilon_k\) holds or both \(m_{k,r}>\epsilon_k\)
and the merit acceptance condition
\(\mathcal A_k(y_{k,j},\mathcal V_k(y_{k,j});\beta)\leq0\) hold.
After accepting \(y_{k,j}\), AI$^2$HAPA sets
\(\epsilon_{k+1}=\epsilon_k\). It sets
\(v_{k+1}=\mathcal V_k(y_{k,j})\) if the merit acceptance condition holds,
and \(v_{k+1}=0\) otherwise.

If no candidate is accepted during a full scan,
AI$^2$HAPA proceeds as follows. If \(m_{k,r}>\epsilon_k\), it replaces
\(\beta\) by \(\beta/\gamma_\tau\) and repeats the scan. Otherwise, it
evaluates the surrogate-gap stopping criterion by choosing
\begin{equation}
\label{eq:aii-model-min-index}
 \hat j_k\in
 \arg\min_{j\in\mathcal J_\eta(x_k)}
 Q_j^{\tau_{k,j}}(y_{k,j};x_k,\theta_k),
 \qquad
 \widehat\tau_k:=
 \max_{j\in\mathcal J_\eta(x_k)}\tau_{k,j}.
\end{equation}
To verify the surrogate-gap condition for approximate
\(d\)-stationarity, we define
\begin{equation}
\label{eq:aii-omega}
 \omega_k:=\left(\sqrt{c\epsilon_k}+
 \sqrt{\frac{\widehat\tau_k}{2}}\,\beta\|v_k\|\right)^2.
\end{equation}
The quantities \(\hat j_k\), \(\widehat\tau_k\), and
\(\omega_k\) are computed from the full scan used to evaluate this
criterion.
The term \(\omega_k\) accounts for the effects of
inexact subproblem solutions and inertial extrapolation.
If \(\Delta_{k,\hat j_k}+\omega_k\leq\epsilon\),
AI$^2$HAPA returns \(x_k\). Lemma~\ref{lem:aii-phaseII-verification} shows
that the returned point is an
\((\epsilon,\eta,\widehat\tau_k)\)-surrogate-gap approximate
\(d\)-stationary point.
If the stopping criterion is not satisfied, AI$^2$HAPA
takes a tolerance-reduction step. It sets \(x_{k+1}=y_{k,\hat j_k}\) if
\(\mathcal A_k(y_{k,\hat j_k},0;\beta)\leq0\), and \(x_{k+1}=x_k\)
otherwise. In either case, it sets \(v_{k+1}=0\) and
\(\epsilon_{k+1}=\epsilon_k/\gamma_\epsilon\).
Algorithm~\ref{alg:aii-hapa} gives the complete procedure.

\begingroup
\begin{algorithm}[H]
\color{black}
\caption{Adaptive inexact inertial HAPA (AI$^2$HAPA)}
\label{alg:aii-hapa}
\AlignedKwIn{$x_0\in S\cap\Omega$, $0\leq\epsilon<\epsilon_0$, $\eta>0$,
$\tau_{\min}>0$, $\gamma_\tau>1$,
$\bar\beta\in[0,1)$, $c\geq0$, and $\gamma_\epsilon>1$}
$v_0\leftarrow0$\;
\For{$k=0,1,2,\ldots$}{
 $\theta_k\leftarrow\Phi(x_k)$\;
 \For{$r=0,1,2,\ldots$}{
  $\beta\leftarrow\bar\beta/\gamma_\tau^r$;~
  $m_{k,r}\leftarrow(\tau_{\min}\beta^2/2)\|v_k\|^2$\;
  \ForEach{$j\in\mathcal J_\eta(x_k)$}{
   Use \(\tau\)-backtracking to obtain
   an admissible pair \((\tau_{k,j},y_{k,j})\)
   and set $\Delta_{k,j}\leftarrow-P(y_{k,j},\theta_k)$\;
   \If{$\Delta_{k,j}>\epsilon_k$ or ($m_{k,r}>\epsilon_k$ and
       $\mathcal A_k(y_{k,j},\mathcal V_k(y_{k,j});\beta)\leq0$)}{
    $(\beta_k,x_{k+1},\epsilon_{k+1})
       \leftarrow(\beta,y_{k,j},\epsilon_k)$\;
    $v_{k+1}\leftarrow\mathcal V_k(y_{k,j})$ if
    $\mathcal A_k(y_{k,j},\mathcal V_k(y_{k,j});\beta)\leq0$,
    and $v_{k+1}\leftarrow0$ otherwise\;
    \textbf{continue the outer \(k\)-loop}\;
   }
  }
  \If{$m_{k,r}>\epsilon_k$}{
   \textbf{continue the \(r\)-loop}\;
  }
  Choose $\hat j_k$ and $\widehat\tau_k$ by
  \eqref{eq:aii-model-min-index}; compute $\omega_k$ by
  \eqref{eq:aii-omega}\;
  \If{$\Delta_{k,\hat j_k}+\omega_k\leq\epsilon$}{
    \Return{\(x_k\) as an
    \((\epsilon,\eta,\widehat\tau_k)\)-surrogate-gap approximate
    \(d\)-stationary point}\;
  }
  $x_{k+1}\leftarrow y_{k,\hat j_k}$ if
  $\mathcal A_k(y_{k,\hat j_k},0;\beta)\leq0$,
  and $x_{k+1}\leftarrow x_k$ otherwise\;
  $(\beta_k,v_{k+1},\epsilon_{k+1})
      \leftarrow(\beta,0,\epsilon_k/\gamma_\epsilon)$\;
  \textbf{continue the outer \(k\)-loop}\;
 }
}
\end{algorithm}
\endgroup

\subsection{\texorpdfstring{HAPA as a Special Case of
AI$^2$HAPA}{HAPA as a Special Case of AI2HAPA}}
\label{subsec:aii-recovery}

The following proposition identifies parameter choices under
which AI$^2$HAPA generates the same sequences \(\{x_k\}\) and
\(\{\epsilon_k\}\) as HAPA.

\begin{proposition}
\label{prop:aii-recovery}
Suppose that Assumption~\ref{ass:basic} holds.
Set \(\bar\beta=c=0\), and choose \(\tau_{\min}=\tau>0\) with
\(\tau\ge L_f+\theta_0\rho_g\).
If HAPA and AI$^2$HAPA use the same inputs
\((x_0,\epsilon,\epsilon_0,\eta,\gamma_\epsilon)\), scan the indices in
the same order, and resolve ties in selecting \(\hat j_k\) in the same way,
then they generate the same sequence \(\{(x_k,\epsilon_k)\}\).
Moreover, either both algorithms run indefinitely or they terminate at
the same iteration.
\end{proposition}

\begin{proof}
We show by induction that both methods have the same
\((x_k,\epsilon_k)\), with \(x_k\in\mathcal L(x_0)\) and \(v_k=0\)
in AI$^2$HAPA. These properties hold at \(k=0\) by initialization.
Suppose both methods reach iteration \(k\) with these properties. Then
\(0\leq\theta_k=\Phi(x_k)\leq\theta_0\) by
Assumption~\ref{ass:basic}\ref{ass:basic:positive} and the definition
of \(\mathcal L(x_0)\).
Since \(\bar\beta=0\), we have \(\beta=m_{k,r}=0\) and
\(\mathcal V_k\equiv0\).
By Lemma~\ref{lem:weak_convexity_majorization}, the first
trial value \(\tau_{\min}=\tau\) satisfies the majorization condition
\eqref{eq:aii-majorization-test}, since
\(\tau\ge L_f+\theta_0\rho_g\ge L_f+\theta_k\rho_g\).
Hence backtracking accepts this value for every visited index \(j\).
With \(\beta=c=0\), both methods compute the unique minimizer of
\(Q_j^\tau(\cdot;x_k,\theta_k)\). Hence \(y_{k,j}=z_{k,j}\), and they
compute the same \(\Delta_{k,j}\).

With \(m_{k,r}=0\), both methods use the same acceptance
condition \(\Delta_{k,j}>\epsilon_k\).
If the descent condition holds at some index,
the common scan order ensures that both methods select the first index
\(j\) satisfying \(\Delta_{k,j}>\epsilon_k\) and accept
\(y:=y_{k,j}=z_{k,j}\).
In that case, both methods set \(x_{k+1}=y\) and
\(\epsilon_{k+1}=\epsilon_k\). Since \(y\in S\) and
\(P(y,\theta_k)=-\Delta_{k,j}<0\), Lemma~\ref{lem:denominator-separation}
gives \(g(y)\ge\delta>0\), and \eqref{eq:parametric_identity} yields
\(\Phi(y)<\Phi(x_k)\).

If \(\Delta_{k,j}\leq\epsilon_k\) for every
\(j\in\mathcal J_\eta(x_k)\), \(m_{k,r}=0\) makes
AI$^2$HAPA evaluate the stopping criterion without another scan.
The identical
surrogate values and tie-breaking rule give the same
\(\hat j_k\). Here, \(\widehat\tau_k=\tau\) because
\(\tau_{k,j}=\tau\) for every scanned index, and \(\omega_k=0\)
because \(c=\beta=0\). Thus both methods return \(x_k\) if
\(\Delta_{k,\hat j_k}\le\epsilon\).

If \(\Delta_{k,\hat j_k}>\epsilon\), let
\(y=y_{k,\hat j_k}=z_{k,\hat j_k}\).
Since \(\epsilon\ge0\), we have
\(P(y,\theta_k)<0\). Lemma~\ref{lem:denominator-separation} again
gives \(g(y)\ge\delta>0\), and \eqref{eq:parametric_identity}
yields \(\Phi(y)<\Phi(x_k)\). Hence
\(\mathcal A_k(y,0;0)=\Phi(y)-\Phi(x_k)<0\), so both methods set
\(x_{k+1}=y\) and \(\epsilon_{k+1}=\epsilon_k/\gamma_\epsilon\).

In either update, the decrease in \(\Phi\) gives
\(x_{k+1}\in\mathcal L(x_0)\).
Since \(\mathcal V_k\equiv0\),
Algorithm~\ref{alg:aii-hapa} sets \(v_{k+1}=0\) on both descent and
tolerance-reduction steps. This completes the induction.
\end{proof}

\section{Convergence Analysis}
\label{sec:aii-hapa}

We first establish finite termination of
\(\tau\)-backtracking and the search over \(\beta\) within each outer
iteration of AI$^2$HAPA, and show that the merit values \(\mathcal E_k\)
are nonincreasing.
We then establish finite termination and complexity bounds for HAPA and
AI$^2$HAPA under the surrogate-gap stopping criterion
with target tolerance \(\epsilon>0\) and derive
the corresponding proximal-residual bounds.
Finally, for runs with \(\epsilon=0\), we show that
the returned point is \(d\)-stationary if the algorithm terminates.
If the algorithm runs indefinitely, every accumulation point of
a specific subsequence of \(\{x_k\}\) is \(d\)-stationary.

\subsection{\texorpdfstring{Inner-Search and Descent Analysis}{Inner-Search and Descent Analysis}}
\label{subsec:aii-search-descent}

\begin{proposition}
\label{prop:aii-lyapunov}
Suppose Assumption~\ref{ass:basic} holds. The following
statements hold for Algorithm~\ref{alg:aii-hapa}.
\begin{enumerate}[label=\textup{(\roman*)},ref=(\roman*)]
\item \label{prop:aii-lyapunov:searches}
At each outer iteration, the search over \(\beta\)
terminates after finitely many scans. Each call to \(\tau\)-backtracking
uses at most \(B_\tau\) trial values and returns
\(\tau_{k,j}\in[\tau_{\min},\overline\tau]\), where
{\color{black}
\[
\begin{aligned}
 \overline\tau
 &:=\max\{\tau_{\min},\gamma_\tau(L_f+\theta_0\rho_g)\},\\
 B_\tau
 &:=1+\left\lceil
 \log_{\gamma_\tau}\max\left\{1,\frac{L_f+\theta_0\rho_g}{\tau_{\min}}\right\}
 \right\rceil.
\end{aligned}
\]
}

\item All generated iterates lie in \(\mathcal L(x_0)\),
and each nonterminal update satisfies
\begin{equation}
\label{eq:aii-energy-drop-controlled}
 \mathcal E_{k+1}
 \leq \mathcal E_k
 -\frac{(1-\beta_k)\tau_{\min}\|v_k\|^2}{g(x_k)}.
\end{equation}
\end{enumerate}
\end{proposition}

\begin{proof}
{
We prove \textup{(i)} and \textup{(ii)} by induction on \(k\).
At initialization, we have
\(x_0\in\mathcal L(x_0)\), \(\epsilon_0>0\), and \(v_0=0\), so
\(\mathcal E_0=\Phi(x_0)=\theta_0\geq0\). Suppose the algorithm reaches
iteration \(k\) with \(x_k\in\mathcal L(x_0)\),
\(\mathcal E_k\leq\mathcal E_0\), and \(\epsilon_k>0\).
Then \(0\leq\theta_k=\Phi(x_k)\leq\theta_0\).

Since \(\theta_k\leq\theta_0\),
Lemma~\ref{lem:weak_convexity_majorization} ensures that the majorization
condition \eqref{eq:aii-majorization-test} holds whenever
\(\tau\geq L_f+\theta_0\rho_g\).
The trial values increase geometrically from
\(\tau_{\min}\) by a factor of \(\gamma_\tau\), so the first trial value
reaching this threshold is at most
\(\overline\tau\). The loop therefore terminates with
\(\tau_{k,j}\in[\tau_{\min},\overline\tau]\).
By the definition of \(B_\tau\), we have
\(\tau_{\min}\gamma_\tau^{B_\tau-1}\geq L_f+\theta_0\rho_g\).
Thus each call to \(\tau\)-backtracking uses at most \(B_\tau\) trial values.
For the search over \(\beta\), we have
\(m_{k,r}=m_{k,0}\gamma_\tau^{-2r}\) at scan \(r\).
The algorithm starts another scan
only if \(m_{k,r}>\epsilon_k\). Since
\(m_{k,r}\to0\) as \(r\to\infty\) and \(\epsilon_k>0\), the search
terminates after finitely many scans.
This proves \textup{(i)} for iteration \(k\).

For a nonterminal iteration \(k\), we first show that
\(\mathcal A_k(x_{k+1},v_{k+1};\beta_k)\leq0\).
If a point \(y_{k,j}\) is accepted during a scan, then
\(x_{k+1}=y_{k,j}\).
If
\(\mathcal A_k(y_{k,j},\mathcal V_k(y_{k,j});\beta_k)\leq0\),
the algorithm retains \(v_{k+1}=\mathcal V_k(y_{k,j})\), so
\(\mathcal A_k(x_{k+1},v_{k+1};\beta_k)\leq0\).
Otherwise, \(y_{k,j}\) must satisfy the descent condition
\(\Delta_{k,j}>\epsilon_k\), and the algorithm sets \(v_{k+1}=0\).
Since \(y_{k,j}\in S\) and \(P(x_{k+1},\theta_k)=-\Delta_{k,j}<0\),
Lemma~\ref{lem:denominator-separation} gives \(g(x_{k+1})>0\).
By \eqref{eq:parametric_identity} and
\eqref{eq:aii-acceptance-functional}, we obtain
\[
 \mathcal A_k(x_{k+1},0;\beta_k)
 =-\frac{\Delta_{k,j}}{g(x_{k+1})}
  -\frac{\beta_k\tau_{\min}\|v_k\|^2}{g(x_k)}<0.
\]
When the algorithm reduces the tolerance, it sets
\(v_{k+1}=0\). If
\(\mathcal A_k(y_{k,\hat j_k},0;\beta_k)\leq0\),
the algorithm sets \(x_{k+1}=y_{k,\hat j_k}\), so
\(\mathcal A_k(x_{k+1},v_{k+1};\beta_k)\leq0\).
Otherwise, it keeps \(x_{k+1}=x_k\), which gives
\(\mathcal A_k(x_k,0;\beta_k)=-\beta_k\tau_{\min}\|v_k\|^2/g(x_k)\leq0\).
In either case, it follows from
\eqref{eq:aii-acceptance-functional} that
\(x_{k+1}\in S\cap\Omega\). Using the definition of \(\mathcal E_k\), we
obtain
{\color{black}
\[
 \mathcal A_k(x_{k+1},v_{k+1};\beta_k)
 =\mathcal E_{k+1}-\mathcal E_k
 +\frac{(1-\beta_k)\tau_{\min}\|v_k\|^2}{g(x_k)}.
\]
The nonpositivity of \(\mathcal A_k(x_{k+1},v_{k+1};\beta_k)\) gives
\eqref{eq:aii-energy-drop-controlled}.}
The sign condition in
Assumption~\ref{ass:basic}\ref{ass:basic:positive} and
\(0\leq\beta_k\leq\bar\beta<1\) then yield
\(0\leq\Phi(x_{k+1})\leq\mathcal E_{k+1}\leq\mathcal E_k
\leq\Phi(x_0)\). Hence
\(x_{k+1}\in\mathcal L(x_0)\).
The tolerance update preserves \(\epsilon_{k+1}>0\),
which closes the induction.
}
\end{proof}

In the HAPA specialization of
Proposition~\ref{prop:aii-recovery}, \(v_k=0\) and hence
\(\mathcal E_k=\Phi(x_k)\) for every generated iterate.
It follows from \eqref{eq:aii-energy-drop-controlled} that
\(\{\Phi(x_k)\}\) is nonincreasing.
The following lemma relates the stopping criterion in
Algorithm~\ref{alg:aii-hapa} to the surrogate-gap condition in
Definition~\ref{def:surrogate_approx_dstationarity}.

\begin{lemma}
\label{lem:aii-phaseII-verification}
Suppose Assumption~\ref{ass:basic} holds.
If Algorithm~\ref{alg:aii-hapa} evaluates the surrogate-gap
stopping criterion at iteration \(k\), then
\begin{equation}
\label{eq:aii-surrogate-gap-bound}
{\color{black}
 \inf_{z\in\mathbb R^n}Q_j^{\widehat\tau_k}(z;x_k,\theta_k)
 \geq-\bigl(\Delta_{k,\hat j_k}+\omega_k\bigr)
 \geq-C_{\rm sg}\epsilon_k,
 \qquad \forall j\in\mathcal J_\eta(x_k),
}
\end{equation}
where \(C_{\rm sg}:=1+
\left(\sqrt c+\sqrt{\overline\tau/\tau_{\min}}\right)^2\).
Moreover, we have
\(\Delta_{k,\hat j_k}+\omega_k\geq0\).
\end{lemma}

\begin{proof}
{
Consider scan \(r\), after which the stopping criterion
is evaluated, and let \(\beta\) be its inertial coefficient.
Since the scan is completed without accepting
any point, an admissible pair \((\tau_{k,j},y_{k,j})\) has been computed
for every \(j\in\mathcal J_\eta(x_k)\).
For \(j\in\mathcal J_\eta(x_k)\), let
\(p\) and \(u\) minimize \(Q_j^{\tau_{k,j}}(\cdot;x_k,\theta_k)\) and
\(Q_j^{\tau_{k,j},\beta}(\cdot;x_k,\theta_k)\), respectively.
By the inner accuracy condition
\eqref{eq:aii-inexactness} and the
\(\tau_{k,j}\)-strong convexity of
\(Q_j^{\tau_{k,j},\beta}(\cdot;x_k,\theta_k)\), we have
\begin{equation}
\label{eq:aii-strong-convexity-estimates}
\color{black}
\begin{gathered}
 \|y_{k,j}-u\|\leq\sqrt{2c\epsilon_k/\tau_{k,j}},\\
 Q_j^{\tau_{k,j},\beta}(y_{k,j};x_k,\theta_k)
 -Q_j^{\tau_{k,j},\beta}(p;x_k,\theta_k)
 \leq c\epsilon_k-\frac{\tau_{k,j}}2\|p-u\|^2.
\end{gathered}
\end{equation}
Using the second inequality in
\eqref{eq:aii-strong-convexity-estimates} and
\(\tau_{k,j}\leq\widehat\tau_k\), we have
\begin{equation}
\label{eq:aii-trial-suboptimality}
\color{black}
\begin{aligned}
 &Q_j^{\tau_{k,j}}(y_{k,j};x_k,\theta_k)
 -Q_j^{\tau_{k,j}}(p;x_k,\theta_k)\\
 &\quad\overset{\eqref{eq:aii-inertial-model}}{=}
       Q_j^{\tau_{k,j},\beta}(y_{k,j};x_k,\theta_k)
       -Q_j^{\tau_{k,j},\beta}(p;x_k,\theta_k)
       +\tau_{k,j}\beta\langle v_k,y_{k,j}-p\rangle\\
 &\quad\overset{\eqref{eq:aii-strong-convexity-estimates}}{\leq}
       c\epsilon_k-\frac{\tau_{k,j}}2\|p-u\|^2
       +\tau_{k,j}\beta\langle v_k,y_{k,j}-u\rangle
       +\tau_{k,j}\beta\langle v_k,u-p\rangle\\
 &\quad\overset{\textup{(a)}}{\leq}
       c\epsilon_k+\tau_{k,j}\beta\|v_k\|
       \sqrt{\frac{2c\epsilon_k}{\tau_{k,j}}}
       +\frac{\tau_{k,j}\beta^2}{2}\|v_k\|^2\\
 &\quad=\left(\sqrt{c\epsilon_k}+
           \sqrt{\frac{\tau_{k,j}}2}\,\beta\|v_k\|\right)^2
         \overset{\eqref{eq:aii-omega}}{\leq}\omega_k.
\end{aligned}
\end{equation}
In \textup{(a)}, we use Cauchy--Schwarz and the first
inequality in \eqref{eq:aii-strong-convexity-estimates} to bound
\(\langle v_k,y_{k,j}-u\rangle\).
By Young's inequality, we have
\(\tau_{k,j}\beta\langle v_k,u-p\rangle
-\frac{\tau_{k,j}}{2}\|u-p\|^2
\leq\frac{\tau_{k,j}\beta^2}{2}\|v_k\|^2\).

Since
\(\widehat\tau_k\geq\tau_{k,j}\), the definition of
\(Q_j^{\tau_{k,j}}\) implies
\(Q_j^{\widehat\tau_k}(z;x_k,\theta_k)
\geq Q_j^{\tau_{k,j}}(z;x_k,\theta_k)\)
for all \(z\in\mathbb R^n\).
We therefore obtain
\[
\begin{aligned}
 \inf_z Q_j^{\widehat\tau_k}(z;x_k,\theta_k)
 &\geq
 \inf_z Q_j^{\tau_{k,j}}(z;x_k,\theta_k)\\
 &\overset{\eqref{eq:aii-trial-suboptimality}}{\geq}
 Q_j^{\tau_{k,j}}(y_{k,j};x_k,\theta_k)-\omega_k\\
 &\overset{\eqref{eq:aii-model-min-index}}{\geq}
 Q_{\hat j_k}^{\tau_{k,\hat j_k}}
 (y_{k,\hat j_k};x_k,\theta_k)-\omega_k\\
 &\overset{\eqref{eq:aii-majorization-test}}{\geq}
 P(y_{k,\hat j_k},\theta_k)-\omega_k
 =-(\Delta_{k,\hat j_k}+\omega_k).
\end{aligned}
\]
This proves the first inequality in
\eqref{eq:aii-surrogate-gap-bound}.
For any \(j\in\mathcal J(x_k)\), we have
\(Q_j^{\widehat\tau_k}(x_k;x_k,\theta_k)=0\), so
\(\inf_z Q_j^{\widehat\tau_k}(z;x_k,\theta_k)\leq0\).
The first inequality in \eqref{eq:aii-surrogate-gap-bound} therefore gives
\(\Delta_{k,\hat j_k}+\omega_k\geq0\).

To prove the second inequality in
\eqref{eq:aii-surrogate-gap-bound}, we use
\(m_{k,r}=\tau_{\min}\beta^2\|v_k\|^2/2\) and
\eqref{eq:aii-omega} to obtain
\begin{equation}
\label{eq:aii-omega-bound}
\color{black}
 \omega_k=
 \left(\sqrt{c\epsilon_k}+
 \sqrt{\frac{\widehat\tau_k m_{k,r}}{\tau_{\min}}}\right)^2
 \leq
 \left(\sqrt c+\sqrt{\frac{\overline\tau}{\tau_{\min}}}\right)^2\epsilon_k.
\end{equation}
The inequality uses \(m_{k,r}\leq\epsilon_k\),
which is required before evaluating the stopping criterion,
and \(\widehat\tau_k\leq\overline\tau\) from
Proposition~\ref{prop:aii-lyapunov}\ref{prop:aii-lyapunov:searches}.
Since no \(y_{k,j}\) in this scan satisfies the descent
condition, we have \(\Delta_{k,\hat j_k}\leq\epsilon_k\).
Adding this inequality to \eqref{eq:aii-omega-bound}
gives the second inequality in \eqref{eq:aii-surrogate-gap-bound}.
}
\end{proof}

\subsection{\texorpdfstring{Finite Termination and Complexity Bounds}{Finite Termination and Complexity Bounds}}
\label{subsec:aii-complexity}

{\color{black}
We bound the numbers of outer iterations and calls to the
inner solver for AI$^2$HAPA, and then derive the corresponding bounds for
HAPA. We distinguish three types of nonterminal outer iterations.
If \(\epsilon_{k+1}=\epsilon_k\) and \(-P(x_{k+1},\theta_k)>\epsilon_k\),
we call iteration \(k\) a \emph{descent step}.
If \(\epsilon_{k+1}=\epsilon_k/\gamma_\epsilon\), we call it a
\emph{tolerance-reduction step}.
The remaining iterations have \(\epsilon_{k+1}=\epsilon_k\) and satisfy
\[
 -P(x_{k+1},\theta_k)\leq\epsilon_k<
 \frac{\tau_{\min}\beta_k^2\|v_k\|^2}{2}
 \quad\text{and}\quad
 \mathcal A_k(x_{k+1},\mathcal V_k(x_{k+1});\beta_k)\leq0.
\]
We refer to iterations with \(\epsilon_{k+1}=\epsilon_k\)
as \emph{fixed-tolerance iterations}.
}
\begin{theorem}
\label{thm:aii-finite-complexity}
Suppose Assumption~\ref{ass:basic} holds,
and let \(0<\epsilon<\epsilon_0\).
Then the following statements hold.
\begin{enumerate}[label=\textup{(\roman*)}]
\item
Algorithm~\ref{alg:aii-hapa} terminates
within \(\mathcal O(\epsilon^{-1})\) outer iterations and returns an
\((\epsilon,\eta,\widehat\tau)\)-surrogate-gap approximate
\(d\)-stationary point
for some \(\widehat\tau\in[\tau_{\min},\overline\tau]\).
\item Algorithm~\ref{alg:aii-hapa} makes
\(\mathcal O(|J|\epsilon^{-1})\) calls to the inner solver.
\end{enumerate}
\end{theorem}

\begin{proof}
{\color{black}
For part~\textup{(i)}, let \(K\geq0\) be an index
for which \(x_K\) is generated.
Proposition~\ref{prop:aii-lyapunov} and
Lemma~\ref{lem:denominator-separation} give \(0<g(x_k)\leq\bar g\)
for every generated iterate.
Since the objective values may increase, we first bound
the sum of positive objective decreases.
The definition of \(\mathcal E_k\) and
\eqref{eq:aii-energy-drop-controlled} yield
\[
 [\Phi(x_{k+1})-\Phi(x_k)]_+
 \leq\frac{\beta_k\tau_{\min}\|v_k\|^2}{g(x_k)}
 \leq\frac{\bar\beta}{1-\bar\beta}(\mathcal E_k-\mathcal E_{k+1}).
\]
Summing over \(k=0,\ldots,K-1\) and using
\([a]_+-[-a]_+=a\), we obtain
\begin{equation}
\label{eq:aii-objective-decrease-sum}
 \begin{aligned}
 \sum_{k=0}^{K-1}[\Phi(x_k)-\Phi(x_{k+1})]_+
 &\leq \Phi(x_0)-\Phi(x_K)
     +\frac{\bar\beta}{1-\bar\beta}(\mathcal E_0-\mathcal E_K)\\
 &\leq\frac{\Phi(x_0)-\Phi^\star}{1-\bar\beta}.
 \end{aligned}
\end{equation}

For each descent step, we have
\[
 \epsilon_k<-P(x_{k+1},\theta_k)
 =g(x_{k+1})\bigl(\Phi(x_k)-\Phi(x_{k+1})\bigr)
 \leq\bar g\bigl(\Phi(x_k)-\Phi(x_{k+1})\bigr).
\]
The equality follows from \eqref{eq:parametric_identity}, and the last
inequality uses \(g(x_{k+1})\leq\bar g\).
For any other fixed-tolerance iteration, we have
\[
 \epsilon_k<\frac{\tau_{\min}\beta_k^2\|v_k\|^2}{2}
 \leq\frac{\bar g\,\bar\beta^2}{2(1-\bar\beta)}
       (\mathcal E_k-\mathcal E_{k+1}).
\]
The last inequality follows from \eqref{eq:aii-energy-drop-controlled},
using \(\beta_k\leq\bar\beta\) and \(g(x_k)\leq\bar g\).
Summing these estimates over the descent steps and the
remaining fixed-tolerance iterations with \(0\leq k<K\), and using the
nonnegativity of \([\Phi(x_k)-\Phi(x_{k+1})]_+\) and
\(\mathcal E_k-\mathcal E_{k+1}\), we obtain
\begin{equation}
\label{eq:aii-fixed-tolerance-sum}
 \begin{aligned}
  \sum_{\substack{0\leq k<K\\\epsilon_{k+1}=\epsilon_k}}\epsilon_k
  &\leq
  \bar g\sum_{k=0}^{K-1}[\Phi(x_k)-\Phi(x_{k+1})]_+
  +\frac{\bar g\,\bar\beta^2}{2(1-\bar\beta)}
   (\mathcal E_0-\mathcal E_K)\\
  &\leq
  \frac{\bar g\,(\Phi(x_0)-\Phi^\star)(1+\bar\beta^2/2)}{1-\bar\beta}.
 \end{aligned}
\end{equation}
The second inequality follows from
\eqref{eq:aii-objective-decrease-sum} and
\(\mathcal E_0-\mathcal E_K\leq\Phi(x_0)-\Phi^\star\).

By \eqref{eq:aii-surrogate-gap-bound}, the
surrogate-gap stopping criterion is satisfied
whenever it is evaluated with \(\epsilon_k\leq\epsilon/C_{\rm sg}\).
A tolerance reduction therefore requires \(\epsilon_k>\epsilon/C_{\rm sg}\)
and sets \(\epsilon_{k+1}=\epsilon_k/\gamma_\epsilon\).
Since \(\epsilon_0>\epsilon\), every generated iterate satisfies
\begin{equation}
\label{eq:aii-positive-working-tolerance}
 \epsilon_k>\frac{\epsilon}{C_{\rm sg}\gamma_\epsilon}.
\end{equation}
Let \(N_R\) denote the number of tolerance-reduction
steps among iterations \(0,\ldots,K-1\).
Since \(\epsilon_K=\epsilon_0\gamma_\epsilon^{-N_R}\),
\eqref{eq:aii-positive-working-tolerance} gives
\(N_R\leq\lceil\log_{\gamma_\epsilon}(C_{\rm sg}\epsilon_0/\epsilon)\rceil\).
Since the sum in \eqref{eq:aii-fixed-tolerance-sum}
has \(K-N_R\) terms, \eqref{eq:aii-positive-working-tolerance} yields
\[
{\color{black}
 \frac{(K-N_R)\epsilon}{C_{\rm sg}\gamma_\epsilon}
 \leq
 \frac{\bar g\,(\Phi(x_0)-\Phi^\star)(1+\bar\beta^2/2)}
      {1-\bar\beta}.
}
\]
Combining this estimate with the bound on \(N_R\), we obtain
\[
 K\leq
 \frac{C_{\rm sg}\gamma_\epsilon\bar g\,(\Phi(x_0)-\Phi^\star)
       (1+\bar\beta^2/2)}{(1-\bar\beta)\epsilon}
 +\left\lceil\log_{\gamma_\epsilon}
      \frac{C_{\rm sg}\epsilon_0}{\epsilon}\right\rceil.
\]
The right-hand side is independent of \(K\) and
therefore rules out an infinite run. Let \(K\) now denote the
terminating iteration index.
The total number of outer iterations is
\(K+1=\mathcal O(\epsilon^{-1})\). At iteration \(K\), the stopping inequality
and \eqref{eq:aii-surrogate-gap-bound} give the claimed surrogate-gap
condition with \(\widehat\tau=\widehat\tau_K\).
Proposition~\ref{prop:aii-lyapunov} gives
\(\tau_{\min}\leq\widehat\tau_K\leq\overline\tau\).

For part~\textup{(ii)}, let \(r_k\) denote the number
of scans after the initial scan at iteration \(k\), for \(k=0,\ldots,K\).
Thus iteration \(k\) uses \(1+r_k\) scans. For \(0\leq r<r_k\), scan \(r\)
is followed by another scan, so \(m_{k,r}>\epsilon_k\).
Using \(m_{k,r}=m_{k,0}\gamma_\tau^{-2r}\) and
\eqref{eq:aii-positive-working-tolerance}, we obtain
\[
 r_k\leq\frac{1}{\epsilon_k}\sum_{r=0}^{r_k-1}m_{k,r}
 \leq\frac{C_{\rm sg}\gamma_\epsilon m_{k,0}}
            {\epsilon(1-\gamma_\tau^{-2})}.
\]
{\color{black}
Summing \eqref{eq:aii-energy-drop-controlled} over \(0\leq k<K\)
and using the definition of \(\mathcal E_K\), we obtain
\[
 \begin{aligned}
  \sum_{k=0}^{K-1}\frac{(1-\beta_k)\tau_{\min}\|v_k\|^2}{g(x_k)}
  &\leq\mathcal E_0-\mathcal E_K\\
  &\leq\Phi(x_0)-\Phi^\star
   -\frac{\tau_{\min}\|v_K\|^2}{g(x_K)}.
 \end{aligned}
\]
We retain the term involving \(v_K\) to account for scans at the terminating
iteration. Moving this term to the left and using
\(\beta_k\leq\bar\beta\) for \(k<K\) and \(g(x_k)\leq\bar g\) for
\(k\leq K\), we obtain}
\[
 (1-\bar\beta)\tau_{\min}\sum_{k=0}^{K}\|v_k\|^2
 \leq \bar g\bigl(\Phi(x_0)-\Phi^\star\bigr).
\]
By
Proposition~\ref{prop:aii-lyapunov}\ref{prop:aii-lyapunov:searches},
each scan uses at most \(|J|B_\tau\) calls to the inner solver.
Summing the scan counts over \(k=0,\ldots,K\) and
substituting \(m_{k,0}=\tau_{\min}\bar\beta^2\|v_k\|^2/2\), we bound
the total number of inner solver calls by
\[
 |J|B_\tau\left(
  K+1+
 \frac{C_{\rm sg}\gamma_\epsilon\bar g\,\bar\beta^2
       \bigl(\Phi(x_0)-\Phi^\star\bigr)}
      {2(1-\bar\beta)(1-\gamma_\tau^{-2})\epsilon}
 \right).
\]
Since \(K+1=\mathcal O(\epsilon^{-1})\)
by part~\textup{(i)} and \(B_\tau\) is independent of \(\epsilon\),
the total number of calls to the inner solver is \(\mathcal O(|J|\epsilon^{-1})\).
}
\end{proof}

We next derive the corresponding bounds under a
proximal-residual stopping criterion.

{\color{black}
\begin{corollary}
\label{cor:aii-residual-complexity}
Suppose Assumption~\ref{ass:basic} holds. For \(\rho>0\), replace the
stopping inequality of Algorithm~\ref{alg:aii-hapa} with
\begin{equation}
\label{eq:aii-residual-stopping-test}
 2\widehat\tau_k
 \bigl(\Delta_{k,\hat j_k}+\omega_k\bigr)\leq\rho^2.
\end{equation}
The resulting variant terminates finitely and returns an iterate \(x_k\)
with \(\mathcal R_{\widehat\tau_k}(x_k)\leq\rho\). As \(\rho\downarrow0\),
it uses \(\mathcal O(\rho^{-2})\) outer iterations and
\(\mathcal O(|J|\rho^{-2})\) calls to the inner solver.
\end{corollary}

\begin{proof}
Compare two runs of Algorithm~\ref{alg:aii-hapa}, one using the
proximal-residual stopping criterion and the other using the
surrogate-gap stopping criterion with target tolerance
\(\epsilon_\rho=\min\{\epsilon_0/2,\rho^2/(2\overline\tau)\}\).
Use the same initialization, scan order, inner solver
outputs, and tie-breaking choices. The runs differ only in the stopping
inequality, so they have the same \((x_k,v_k,\epsilon_k)\) and make the
same inner solver calls up to the first termination.
Whenever the surrogate-gap stopping criterion holds, we have
\[
 2\widehat\tau_k(\Delta_{k,\hat j_k}+\omega_k)
 \leq 2\overline\tau\epsilon_\rho\leq\rho^2,
\]
so the run using the proximal-residual stopping criterion
terminates no later than the run using the surrogate-gap stopping criterion.
Theorem~\ref{thm:aii-finite-complexity} gives both
complexity bounds
because \(\epsilon_\rho=\rho^2/(2\overline\tau)\) for all sufficiently
small \(\rho\). At the returned iterate,
Lemma~\ref{lem:aii-phaseII-verification} and
Proposition~\ref{prop:surrogate_gap_controls_residual} give
\(\mathcal R_{\widehat\tau_k}(x_k)^2
 \leq 2\widehat\tau_k(\Delta_{k,\hat j_k}+\omega_k)
 \leq\rho^2\).
\end{proof}

{\color{black}
By Proposition~\ref{prop:aii-recovery}, the preceding complexity bounds
also apply to HAPA under the surrogate-gap and proximal-residual stopping
criteria.

\begin{corollary}[Complexity of HAPA]
\label{cor:hapa-complexity}
{\color{black}
Suppose Assumption~\ref{ass:basic} holds, and let \(\tau>0\) satisfy
\(\tau\geq L_f+\theta_0\rho_g\). Then the following statements hold.
\begin{enumerate}[label=\textup{(\roman*)},ref=(\roman*)]
\item \label{cor:hapa-complexity:gap}
For \(0<\epsilon<\epsilon_0\), HAPA terminates and returns an
\((\epsilon,\eta,\tau)\)-surrogate-gap approximate \(d\)-stationary point.
The total number of outer iterations, including the
terminating iteration, is at most
\begin{equation}
\label{eq:hapa-outer-iteration-bound}
 1+\left\lceil
 \frac{\gamma_\epsilon\bar g\bigl(\Phi(x_0)-\Phi^\star\bigr)}{\epsilon}
 \right\rceil.
\end{equation}
Moreover, HAPA solves \(\mathcal O(|J|\epsilon^{-1})\) surrogate subproblems.

\item
For \(\rho>0\), the variant of HAPA with stopping criterion
\(2\tau\Delta_{k,\hat j_k}\leq\rho^2\) terminates and returns a point
\(x\) satisfying \(\mathcal R_\tau(x)\leq\rho\).
As \(\rho\downarrow0\), it uses \(\mathcal O(\rho^{-2})\) outer iterations
and solves \(\mathcal O(|J|\rho^{-2})\) surrogate subproblems.
If \(0<\rho^2/(2\tau)<\epsilon_0\), the bound in
part~\ref{cor:hapa-complexity:gap} also holds with \(\epsilon\) replaced by
\(\rho^2/(2\tau)\).
\end{enumerate}
}
\end{corollary}

\begin{proof}
The specialization \(\bar\beta=c=0\) and
\(\tau_{\min}=\tau\) in Proposition~\ref{prop:aii-recovery} gives
\(\widehat\tau_k=\tau\) and \(\omega_k=0\) whenever the stopping criterion
is evaluated. Each call to the inner solver in this specialization
solves one HAPA proximal subproblem exactly. Theorem~\ref{thm:aii-finite-complexity}
therefore applies to HAPA.

{\color{black}
Let \(K\) be the index of the terminating outer iteration,
so that the total number of outer iterations is \(K+1\).
A tolerance-reduction step
satisfies \(\epsilon_k\geq\Delta_{k,\hat j_k}>\epsilon\), so the
initialization and tolerance updates give
\(\epsilon_k>\epsilon/\gamma_\epsilon\) for every generated iterate.
On a descent step, we have
\(-P(x_{k+1},\theta_k)>\epsilon_k>\epsilon/\gamma_\epsilon\).
On a tolerance-reduction step, we have
\(-P(x_{k+1},\theta_k)=\Delta_{k,\hat j_k}>\epsilon>\epsilon/\gamma_\epsilon\).
Hence, by \eqref{eq:parametric_identity} and
\eqref{eq:level_set_denominator_bound}, we have
\[
 \Phi(x_k)-\Phi(x_{k+1})
 =\frac{-P(x_{k+1},\theta_k)}{g(x_{k+1})}
 >\frac{\epsilon}{\gamma_\epsilon\bar g},
 \qquad 0\leq k<K.
\]
Summing over \(k=0,\ldots,K-1\), we obtain
\[
{\color{black}
 \frac{K\epsilon}{\gamma_\epsilon\bar g}
 \leq
 \sum_{k=0}^{K-1}\bigl(\Phi(x_k)-\Phi(x_{k+1})\bigr)
 =\Phi(x_0)-\Phi(x_K)
 \leq\Phi(x_0)-\Phi^\star.
}
\]
The outer-iteration bound
\eqref{eq:hapa-outer-iteration-bound} follows. Since each outer iteration
solves at most \(|J|\) surrogate subproblems, the subproblem complexity
follows as well.
}

For HAPA, the proximal-residual stopping criterion
\eqref{eq:aii-residual-stopping-test} reduces to
\(2\tau\Delta_{k,\hat j_k}\leq\rho^2\).
{\color{black}
If \(2\tau\Delta_{k,\hat j_k}>\rho^2\), then
\(P(z_{k,\hat j_k},\theta_k)=-\Delta_{k,\hat j_k}<0\).
Lemma~\ref{lem:denominator-separation} gives \(g(z_{k,\hat j_k})>0\).
Hence \eqref{eq:parametric_identity} and \eqref{eq:aii-acceptance-functional}
give
\[
 \mathcal A_k(z_{k,\hat j_k},0;0)
 =-\frac{\Delta_{k,\hat j_k}}{g(z_{k,\hat j_k})}<0.
\]
Thus, with the proximal-residual stopping criterion,
HAPA and this specialization of AI$^2$HAPA both set
\(x_{k+1}=z_{k,\hat j_k}\) and
\(\epsilon_{k+1}=\epsilon_k/\gamma_\epsilon\) at this step.}
Corollary~\ref{cor:aii-residual-complexity} therefore also applies to
this HAPA variant with residual \(\mathcal R_\tau\).
Substituting \(\epsilon=\rho^2/(2\tau)\) into
\eqref{eq:hapa-outer-iteration-bound} gives
the explicit outer-iteration bound in part~\textup{(ii)}
when \(0<\rho^2/(2\tau)<\epsilon_0\).
\end{proof}
}
}

\subsection{\texorpdfstring{Subsequential \(d\)-Stationarity}{Subsequential d-Stationarity}}
\label{subsec:aii-nonterminating}

We establish subsequential \(d\)-stationarity
of Algorithm~\ref{alg:aii-hapa} with \(\epsilon=0\).
The following lemma shows how the surrogate-gap
condition with vanishing tolerances yields \(d\)-stationarity at the
limit of a convergent sequence.

{
\begin{lemma}
\label{lem:asymptotic_consistency}

Suppose Assumption~\ref{ass:basic} holds, and fix \(\eta>0\).
Let \(\{x_\ell\}\subseteq\mathcal L(x_0)\) converge to
\(\bar x\). Assume \(\epsilon_\ell\to0\), with
\(\epsilon_\ell\geq0\) and \(\tau_\ell\in[\underline\tau,\overline\tau]\)
for all \(\ell\), where \(0<\underline\tau\leq\overline\tau<\infty\).
Suppose that, for every \(\ell\), we have
\begin{equation}
\label{eq:asymptotic_consistency}
    \inf_{z\in\mathbb R^n}
    {Q_j^{\tau_\ell}(z;x_\ell,\Phi(x_\ell))}
    \ge-\epsilon_\ell,
    \qquad
    \forall j\in\mathcal J_\eta(x_\ell).
\end{equation}
Then \(\bar x\) is a \(d\)-stationary point of \(\Phi\).

\end{lemma}

\begin{proof}
By Assumption~\ref{ass:basic}\ref{ass:basic:separation},
\(\mathcal L(x_0)\) is compact, so
\(\bar x\in\mathcal L(x_0)\subseteq S\cap\Omega\).
By continuity, we have
\(\Phi(x_\ell)\to\Phi(\bar x)\) and
\(g(x_\ell)-g_j(x_\ell)\to0\) for every
\(j\in\mathcal J(\bar x)\).
Since \(\eta>0\) and
\(\mathcal J(\bar x)\) is finite, we have
\(\mathcal J(\bar x)\subseteq\mathcal J_\eta(x_\ell)\) for all
sufficiently large \(\ell\).
For these \(\ell\) and every \(z\in S\), increasing the
surrogate parameter from \(\tau_\ell\) to \(\overline\tau\) adds the
nonnegative term
\(\tfrac12(\overline\tau-\tau_\ell)\|z-x_\ell\|^2\) to the
surrogate
\(Q_j^{\tau_\ell}(\cdot;x_\ell,\Phi(x_\ell))\).
Thus \eqref{eq:asymptotic_consistency} gives
\[
 Q_j^{\overline\tau}(z;x_\ell,\Phi(x_\ell))
 \geq Q_j^{\tau_\ell}(z;x_\ell,\Phi(x_\ell))\geq-\epsilon_\ell,
 \qquad \forall j\in\mathcal J(\bar x).
\]
For any \(z\in S\) and
\(j\in\mathcal J(\bar x)\), passing to the limit in the preceding
inequality as \(\ell\to\infty\), we obtain
\(Q_j^{\overline\tau}(z;\bar x,\Phi(\bar x))\geq0\),
since \(\overline\tau\) is fixed,
\(Q_j^{\overline\tau}(z;\cdot,\cdot)\) is continuous, and
\(\epsilon_\ell\to0\).
If \(z\notin S\), then
\(Q_j^{\overline\tau}(z;\bar x,\Phi(\bar x))=+\infty\) because
\(\psi(z)=+\infty\). Thus condition \textup{(v)} of
Proposition~\ref{prop:exact_stationarity_characterization} holds,
and \(\bar x\) is a \(d\)-stationary point of \(\Phi\).
\end{proof}
}

The following theorem establishes subsequential
\(d\)-stationarity of AI$^2$HAPA.

\begin{theorem}
\label{thm:aii-subsequential}
{
Suppose Assumption~\ref{ass:basic} holds, and run
Algorithm~\ref{alg:aii-hapa} with \(\epsilon=0\).
}
\begin{enumerate}[label=\textup{(\roman*)}]
\item If the algorithm does not terminate, then \(\epsilon_k\to0\), and
the tolerance-reduction index set
\(\mathcal K_R:=\{k\in\mathbb N:\epsilon_{k+1}<\epsilon_k\}\)
is infinite.
Every accumulation point of
\(\{x_k\}_{k\in\mathcal K_R}\) is a \(d\)-stationary
point of \(\Phi\).
\item If the algorithm terminates at iteration \(K\),
the returned point \(x_K\) satisfies the \((0,\eta,\widehat\tau_K)\)
surrogate-gap condition, with
\(\widehat\tau_K\in[\tau_{\min},\overline\tau]\),
and is a \(d\)-stationary point of \(\Phi\).
\end{enumerate}
\end{theorem}

\begin{proof}
{\color{black}
The initialization and updates preserve
\(\epsilon_k>0\), so the inner searches terminate by
Proposition~\ref{prop:aii-lyapunov}.
The estimate \eqref{eq:aii-fixed-tolerance-sum}, derived in
the proof of Theorem~\ref{thm:aii-finite-complexity}, remains valid for every
\(K\geq1\) when \(\epsilon=0\).

Suppose first that the algorithm runs indefinitely.
If tolerance reductions occurred only finitely
many times, there would exist \(k_0\) and \(\bar\epsilon>0\) such that
\(\epsilon_k=\bar\epsilon\) for all \(k\geq k_0\).
For every \(K>k_0\), the left-hand side of
\eqref{eq:aii-fixed-tolerance-sum} would then be at least
\((K-k_0)\bar\epsilon\), contradicting
\eqref{eq:aii-fixed-tolerance-sum} as \(K\to\infty\).
Thus \(\mathcal K_R\) is infinite. Since \(\epsilon_k\) is unchanged
between reductions and is divided by \(\gamma_\epsilon>1\) at each
reduction, we have \(\epsilon_k\to0\).

The iterates lie in the compact set \(\mathcal L(x_0)\)
by Proposition~\ref{prop:aii-lyapunov} and
Assumption~\ref{ass:basic}\ref{ass:basic:separation}. Let \(\bar x\) be an
arbitrary accumulation point of \(\{x_k\}_{k\in\mathcal K_R}\), and choose
a subsequence \(x_{k_\ell}\to\bar x\) with \(k_\ell\in\mathcal K_R\).
At each iteration \(k_\ell\), the algorithm evaluates the surrogate-gap
stopping criterion. By Proposition~\ref{prop:aii-lyapunov} and
\eqref{eq:aii-surrogate-gap-bound}, Lemma~\ref{lem:asymptotic_consistency}
applies to \(\{x_{k_\ell}\}\) with
\(\tau_\ell=\widehat\tau_{k_\ell}\in[\tau_{\min},\overline\tau]\) and
\(\epsilon_\ell=C_{\rm sg}\epsilon_{k_\ell}\to0\).
Hence \(\bar x\) is a \(d\)-stationary point of \(\Phi\).

If the algorithm terminates at iteration \(K\), the stopping criterion with
\(\epsilon=0\) and the nonnegativity in
Lemma~\ref{lem:aii-phaseII-verification} give
\(\Delta_{K,\hat j_K}+\omega_K=0\).
The first inequality in \eqref{eq:aii-surrogate-gap-bound}
then gives the
\((0,\eta,\widehat\tau_K)\) surrogate-gap condition. Since
\(\mathcal J(x_K)\subseteq\mathcal J_\eta(x_K)\),
Proposition~\ref{prop:exact_stationarity_characterization}\textup{(v)}
therefore implies that \(x_K\) is a \(d\)-stationary point of \(\Phi\).
}
\end{proof}

Under Assumption~\ref{ass:basic}, let HAPA be run with
\(\epsilon=0\) and a fixed parameter \(\tau>0\) satisfying
\(\tau\geq L_f+\theta_0\rho_g\). By
Proposition~\ref{prop:aii-recovery}, the conclusions of
Theorem~\ref{thm:aii-subsequential} also hold for HAPA, with
\(\widehat\tau_K=\tau\) in the finite-termination case.

\section{Numerical Experiments}
\label{sec:numerical_experiments}

We evaluate HAPA and AI$^2$HAPA on sparse recovery and robust
Sharpe-ratio-type problems.
All algorithms are implemented in Python and run on
an Ubuntu 22.04 server equipped with an Intel Xeon Silver 4210R
processor (2.40 GHz) and 15 GiB of RAM.
In all tables, boldface indicates the smallest
displayed value for each metric and configuration.
The code for reproducing the numerical experiments is available at
\url{https://github.com/ChangGeHundredfold/HAPA-AI2HAPA}.

\subsection{\texorpdfstring{Sparse Recovery}{Sparse Recovery}}
\label{subsec:sparse_recovery}
\label{subsec:sparse_recovery_experiment}

We consider the sparse-recovery problem
\cite{Yuan2023,LiShenZhangZhou2022}
\begin{equation}
\label{eq:sparse-recovery-model}
\min_{0<\|x\|_\infty\le \vartheta}\quad
F(x):=
\frac{
\frac12\|Gx-y\|_2^2+\gamma\|x\|_1
}{
\gamma\sum_{j=1}^k |x|_{[j]}
}.
\end{equation}
Here \(G\in\mathbb R^{m\times n}\) is the design matrix and
\(y\in\mathbb R^m\) is the observation vector.
We write \(|x|_{[j]}\) for the \(j\)th largest absolute component of \(x\).
The denominator is the maximum of the linear
functions \(x\mapsto\gamma\sum_{i\in I}s_ix_i\), where \(I\) ranges
over all \(k\)-element subsets of \(\{1,\ldots,n\}\) and
\(s_i\in\{-1,1\}\) for \(i\in I\).
For \(y\ne0\), \(F\) is continuous on the feasible set
and tends to \(+\infty\) as \(x\to0\). Hence the box constraint ensures
compactness of the initial sublevel set for any feasible initial point
\(x_0\), as required by
Assumption~\ref{ass:basic}\ref{ass:basic:separation}.

We construct \(G\) from
\texttt{e2006tfidf}, \texttt{news20}, \texttt{sector}, and
\texttt{TDT2}\footnote{{Data sources:
\url{http://www.cad.zju.edu.cn/home/dengcai/Data/TextData.html} and
\url{https://www.csie.ntu.edu.tw/~cjlin/libsvm/}.}}
by sampling \(m\) nonzero rows and then \(n\) columns
with nonzero norm on the sampled rows. Each selected column is scaled
to Euclidean norm \(1/\sqrt n\). The problem sizes are
\[
(m,n)\in\{(1000,1024),(1000,2048),(1024,1000),(2048,1000)\}.
\]
{
We set \(k=100\), \(\gamma=0.1/m\), and \(\vartheta=4\).
The support of \(x^\natural\) is chosen uniformly from
all \(k\)-element subsets of \(\{1,\ldots,n\}\), and its nonzero
entries are drawn independently from \(\mathcal N(0,1)\).
The observation vector is generated as
\(y=Gx^\natural+0.1\|Gx^\natural\|_2\zeta/\|\zeta\|_2\), where
\(\zeta\sim\mathcal N(0,I_m)\).
}
{\color{black}
We compare HAPA and AI$^2$HAPA with a Dinkelbach-type
algorithm (DPA) \cite{Dinkelbach1967}, PGSA-BE \cite{LiShenZhangZhou2022},
enhanced e-PSA \cite{BotDaoLi2022}, PCD \cite{Yuan2023}, and
Adaptive FSPS-NLS \cite{BotLiTao2025}.
On each instance, all methods start from the same
initial point \(x_0=0.1\xi\), where \(\xi\sim\mathcal N(0,I_n)\).
}

{\color{black}
The minimizer of the AI$^2$HAPA surrogate
\eqref{eq:aii-inertial-model} is given in closed form by
\[
\Pi_{[-\vartheta,\vartheta]^n}
\left(
 \operatorname{soft}\left(
 x_k+\beta v_k-
 \frac{G^\top(Gx_k-y)-\theta_k\nabla g_j(x_k)}{\tau},
 \frac{\gamma}{\tau}
 \right)
\right).
\]
Here \(\operatorname{soft}(u,\lambda)=
\operatorname{sign}(u)\max\{|u|-\lambda,0\}\).
The HAPA update uses the same formula with \(\beta=0\).
The subproblems in PGSA-BE and enhanced e-PSA admit
similar closed-form solutions.
}
For HAPA and AI$^2$HAPA, we set
\((\epsilon_0,\epsilon,\eta,\gamma_\epsilon)=(10^{-8},10^{-16},10^{-8},2)\).
We use \(\tau=L_f\) for HAPA and
\((\tau_{\min},\gamma_\tau,\bar\beta,c)=(0.375L_f,1.5,0.6,0)\)
for AI$^2$HAPA, where \(L_f=\|G\|_2^2\).
For all methods, each run is limited
to 100 seconds. After at least \(q=500\) accepted
updates, we terminate a run if
\[
 \frac{1}{q}\sum_{\ell=k-q+1}^{k}
 \frac{|F(x_\ell)-F(x_{\ell-1})|}
      {\max\{1,|F(x_{\ell-1})|\}}
 \le 10^{-12}.
\]

{\color{black}
Table~\ref{tab:sparse-combined-means}
reports the mean final objective values, proximal residuals
\(\mathcal R_{L_f}\), and running times (in seconds) over five instances
for each data set and problem size.
AI$^2$HAPA attains the shortest mean running time in
most configurations, while achieving mean objective values comparable
to the best reported values. Both HAPA and AI$^2$HAPA attain small
mean proximal residuals across all tested configurations.
}

\begingroup
\color{black}
\fontsize{7.4}{9.2}\selectfont
\setlength{\tabcolsep}{1.15pt}
\renewcommand{\arraystretch}{1.05}
\begin{longtable}{@{}llccccccc@{}}
\caption{Computational results for sparse recovery.
Proximal residuals are evaluated at \(\tau=L_f\).}\label{tab:sparse-combined-means}\\
\toprule
$(m,n)$ & Metric & DPA & PGSA-BE & \shortstack{enhanced\\e-PSA} & PCD & HAPA & AI$^2$HAPA & \shortstack{Adaptive\\FSPS-NLS} \\
\midrule
\endfirsthead
\multicolumn{9}{l}{\small\textbf{\tablename~\thetable}\enspace (continued)}\\
\toprule
$(m,n)$ & Metric & DPA & PGSA-BE & \shortstack{enhanced\\e-PSA} & PCD & HAPA & AI$^2$HAPA & \shortstack{Adaptive\\FSPS-NLS} \\
\midrule
\endhead
\midrule
\multicolumn{9}{r}{Continued on next page}\\
\endfoot
\bottomrule
\endlastfoot
\multicolumn{9}{l}{\texttt{e2006tfidf}}\\*
\((1000,1024)\) & obj & \(1.0932\) & \(1.0625\) & \(1.0549\) & \(1.0689\) & \(\mathbf{1.0530}\) & \(1.0591\) & \(1.0563\) \\*
 & \(\mathcal R_\tau\) & \(\mathbf{7.60\!\times\!10^{-10}}\) & \(8.04\!\times\!10^{-9}\) & \(1.60\!\times\!10^{-8}\) & \(3.93\!\times\!10^{-6}\) & \(1.09\!\times\!10^{-8}\) & \(3.81\!\times\!10^{-9}\) & \(1.49\!\times\!10^{-4}\) \\*
 & time (s) & \(14.174\) & \(9.568\) & \(63.471\) & \(37.497\) & \(\mathbf{8.985}\) & \(14.186\) & \(21.608\) \\
\addlinespace[2pt]
\((1000,2048)\) & obj & \(1.0770\) & \(1.0382\) & \(1.0344\) & \(1.0569\) & \(\mathbf{1.0337}\) & \(1.0366\) & \(1.0363\) \\*
 & \(\mathcal R_\tau\) & \(\mathbf{9.78\!\times\!10^{-10}}\) & \(7.29\!\times\!10^{-9}\) & \(1.55\!\times\!10^{-7}\) & \(4.39\!\times\!10^{-6}\) & \(2.50\!\times\!10^{-8}\) & \(3.79\!\times\!10^{-9}\) & \(1.45\!\times\!10^{-4}\) \\*
 & time (s) & \(27.682\) & \(19.739\) & \(92.020\) & \(48.647\) & \(46.028\) & \(\mathbf{16.803}\) & \(43.692\) \\
\addlinespace[2pt]
\((1024,1000)\) & obj & \(1.0945\) & \(1.0515\) & \(1.0527\) & \(1.0629\) & \(1.0528\) & \(\mathbf{1.0480}\) & \(1.0532\) \\*
 & \(\mathcal R_\tau\) & \(\mathbf{6.66\!\times\!10^{-10}}\) & \(5.54\!\times\!10^{-9}\) & \(2.03\!\times\!10^{-7}\) & \(6.59\!\times\!10^{-6}\) & \(9.35\!\times\!10^{-9}\) & \(2.74\!\times\!10^{-9}\) & \(1.57\!\times\!10^{-4}\) \\*
 & time (s) & \(11.026\) & \(\mathbf{5.900}\) & \(51.374\) & \(31.378\) & \(15.897\) & \(6.371\) & \(26.608\) \\
\addlinespace[2pt]
\((2048,1000)\) & obj & \(1.1193\) & \(\mathbf{1.0855}\) & \(1.0920\) & \(1.0886\) & \(1.0889\) & \(1.0860\) & \(1.0925\) \\*
 & \(\mathcal R_\tau\) & \(\mathbf{3.91\!\times\!10^{-10}}\) & \(3.59\!\times\!10^{-9}\) & \(2.56\!\times\!10^{-9}\) & \(7.38\!\times\!10^{-7}\) & \(1.05\!\times\!10^{-9}\) & \(2.33\!\times\!10^{-9}\) & \(6.56\!\times\!10^{-5}\) \\*
 & time (s) & \(15.357\) & \(10.972\) & \(34.349\) & \(90.545\) & \(\mathbf{4.980}\) & \(6.698\) & \(23.205\) \\
\addlinespace[2pt]
\midrule
\multicolumn{9}{l}{\texttt{news20}}\\*
\((1000,1024)\) & obj & \(1.0932\) & \(1.0567\) & \(1.0561\) & \(1.0711\) & \(1.0548\) & \(\mathbf{1.0532}\) & \(1.0561\) \\*
 & \(\mathcal R_\tau\) & \(\mathbf{5.08\!\times\!10^{-10}}\) & \(3.57\!\times\!10^{-9}\) & \(1.32\!\times\!10^{-8}\) & \(5.46\!\times\!10^{-7}\) & \(8.49\!\times\!10^{-9}\) & \(3.28\!\times\!10^{-9}\) & \(1.67\!\times\!10^{-4}\) \\*
 & time (s) & \(7.022\) & \(3.689\) & \(46.133\) & \(38.940\) & \(5.295\) & \(\mathbf{2.167}\) & \(21.465\) \\
\addlinespace[2pt]
\((1000,2048)\) & obj & \(1.0756\) & \(1.0362\) & \(\mathbf{1.0339}\) & \(1.0784\) & \(1.0342\) & \(1.0363\) & \(1.0360\) \\*
 & \(\mathcal R_\tau\) & \(4.65\!\times\!10^{-9}\) & \(3.89\!\times\!10^{-9}\) & \(1.80\!\times\!10^{-7}\) & \(7.31\!\times\!10^{-6}\) & \(2.92\!\times\!10^{-9}\) & \(\mathbf{1.59\!\times\!10^{-9}}\) & \(1.50\!\times\!10^{-4}\) \\*
 & time (s) & \(33.119\) & \(19.222\) & \(68.181\) & \(26.826\) & \(16.454\) & \(\mathbf{9.033}\) & \(36.535\) \\
\addlinespace[2pt]
\((1024,1000)\) & obj & \(1.0886\) & \(\mathbf{1.0517}\) & \(1.0519\) & \(1.0657\) & \(1.0521\) & \(1.0525\) & \(1.0519\) \\*
 & \(\mathcal R_\tau\) & \(\mathbf{5.04\!\times\!10^{-10}}\) & \(9.09\!\times\!10^{-10}\) & \(3.28\!\times\!10^{-9}\) & \(6.35\!\times\!10^{-6}\) & \(1.45\!\times\!10^{-9}\) & \(5.71\!\times\!10^{-9}\) & \(1.63\!\times\!10^{-4}\) \\*
 & time (s) & \(6.223\) & \(4.255\) & \(38.373\) & \(45.110\) & \(4.635\) & \(\mathbf{3.242}\) & \(17.875\) \\
\addlinespace[2pt]
\((2048,1000)\) & obj & \(1.1389\) & \(1.0921\) & \(1.0926\) & \(1.0914\) & \(1.0920\) & \(\mathbf{1.0900}\) & \(1.0925\) \\*
 & \(\mathcal R_\tau\) & \(2.41\!\times\!10^{-10}\) & \(1.44\!\times\!10^{-10}\) & \(\mathbf{1.40\!\times\!10^{-10}}\) & \(2.07\!\times\!10^{-6}\) & \(1.48\!\times\!10^{-9}\) & \(4.83\!\times\!10^{-9}\) & \(7.12\!\times\!10^{-5}\) \\*
 & time (s) & \(10.366\) & \(3.195\) & \(30.768\) & \(58.091\) & \(3.844\) & \(\mathbf{2.011}\) & \(16.811\) \\
\addlinespace[2pt]
\midrule
\multicolumn{9}{l}{\texttt{sector}}\\*
\((1000,1024)\) & obj & \(1.0887\) & \(1.0529\) & \(1.0517\) & \(1.0652\) & \(\mathbf{1.0512}\) & \(1.0517\) & \(1.0541\) \\*
 & \(\mathcal R_\tau\) & \(\mathbf{5.10\!\times\!10^{-10}}\) & \(3.09\!\times\!10^{-9}\) & \(6.02\!\times\!10^{-7}\) & \(8.09\!\times\!10^{-7}\) & \(3.78\!\times\!10^{-9}\) & \(3.33\!\times\!10^{-9}\) & \(1.68\!\times\!10^{-4}\) \\*
 & time (s) & \(15.192\) & \(5.578\) & \(69.987\) & \(46.292\) & \(8.806\) & \(\mathbf{4.214}\) & \(28.511\) \\
\addlinespace[2pt]
\((1000,2048)\) & obj & \(1.0728\) & \(1.0473\) & \(1.0415\) & \(1.0760\) & \(1.0405\) & \(\mathbf{1.0402}\) & \(1.0415\) \\*
 & \(\mathcal R_\tau\) & \(\mathbf{1.46\!\times\!10^{-9}}\) & \(1.67\!\times\!10^{-5}\) & \(1.19\!\times\!10^{-7}\) & \(8.57\!\times\!10^{-6}\) & \(1.01\!\times\!10^{-8}\) & \(3.05\!\times\!10^{-9}\) & \(1.63\!\times\!10^{-4}\) \\*
 & time (s) & \(11.421\) & \(7.954\) & \(60.055\) & \(40.824\) & \(8.248\) & \(\mathbf{5.188}\) & \(19.719\) \\
\addlinespace[2pt]
\((1024,1000)\) & obj & \(1.0828\) & \(1.0523\) & \(1.0508\) & \(1.0614\) & \(\mathbf{1.0496}\) & \(1.0519\) & \(1.0551\) \\*
 & \(\mathcal R_\tau\) & \(\mathbf{9.58\!\times\!10^{-10}}\) & \(4.71\!\times\!10^{-9}\) & \(1.09\!\times\!10^{-7}\) & \(3.85\!\times\!10^{-6}\) & \(5.06\!\times\!10^{-9}\) & \(4.75\!\times\!10^{-9}\) & \(1.81\!\times\!10^{-4}\) \\*
 & time (s) & \(10.623\) & \(5.790\) & \(56.027\) & \(32.666\) & \(9.746\) & \(\mathbf{4.742}\) & \(15.740\) \\
\addlinespace[2pt]
\((2048,1000)\) & obj & \(1.1021\) & \(1.0877\) & \(1.0940\) & \(1.0886\) & \(1.0912\) & \(\mathbf{1.0870}\) & \(1.0934\) \\*
 & \(\mathcal R_\tau\) & \(\mathbf{6.37\!\times\!10^{-10}}\) & \(3.57\!\times\!10^{-9}\) & \(2.72\!\times\!10^{-8}\) & \(7.19\!\times\!10^{-6}\) & \(4.96\!\times\!10^{-9}\) & \(2.24\!\times\!10^{-9}\) & \(9.53\!\times\!10^{-5}\) \\*
 & time (s) & \(16.174\) & \(15.749\) & \(52.339\) & \(39.781\) & \(7.558\) & \(\mathbf{3.950}\) & \(25.060\) \\
\addlinespace[2pt]
\midrule
\multicolumn{9}{l}{\texttt{TDT2}}\\*
\((1000,1024)\) & obj & \(1.1060\) & \(\mathbf{1.0599}\) & \(1.0633\) & \(1.0745\) & \(1.0618\) & \(1.0613\) & \(1.0618\) \\*
 & \(\mathcal R_\tau\) & \(\mathbf{6.79\!\times\!10^{-10}}\) & \(1.97\!\times\!10^{-9}\) & \(8.74\!\times\!10^{-9}\) & \(3.61\!\times\!10^{-7}\) & \(3.45\!\times\!10^{-9}\) & \(7.39\!\times\!10^{-10}\) & \(1.40\!\times\!10^{-4}\) \\*
 & time (s) & \(8.420\) & \(2.695\) & \(21.408\) & \(35.718\) & \(2.586\) & \(\mathbf{1.628}\) & \(12.297\) \\
\addlinespace[2pt]
\((1000,2048)\) & obj & \(1.0699\) & \(\mathbf{1.0687}\) & \(1.0701\) & \(1.0727\) & \(1.0705\) & \(1.0720\) & \(1.0738\) \\*
 & \(\mathcal R_\tau\) & \(\mathbf{3.69\!\times\!10^{-10}}\) & \(4.55\!\times\!10^{-9}\) & \(1.34\!\times\!10^{-8}\) & \(2.98\!\times\!10^{-6}\) & \(7.70\!\times\!10^{-9}\) & \(2.59\!\times\!10^{-9}\) & \(1.70\!\times\!10^{-4}\) \\*
 & time (s) & \(22.970\) & \(4.139\) & \(42.790\) & \(45.677\) & \(4.845\) & \(\mathbf{2.272}\) & \(14.320\) \\
\addlinespace[2pt]
\((1024,1000)\) & obj & \(1.0981\) & \(1.0623\) & \(1.0686\) & \(1.0662\) & \(1.0685\) & \(\mathbf{1.0614}\) & \(1.0670\) \\*
 & \(\mathcal R_\tau\) & \(\mathbf{4.37\!\times\!10^{-10}}\) & \(1.75\!\times\!10^{-9}\) & \(6.02\!\times\!10^{-9}\) & \(5.18\!\times\!10^{-6}\) & \(2.26\!\times\!10^{-9}\) & \(5.57\!\times\!10^{-10}\) & \(1.34\!\times\!10^{-4}\) \\*
 & time (s) & \(5.443\) & \(3.402\) & \(22.805\) & \(22.060\) & \(2.751\) & \(\mathbf{1.712}\) & \(13.196\) \\
\addlinespace[2pt]
\((2048,1000)\) & obj & \(1.1060\) & \(\mathbf{1.0826}\) & \(1.0917\) & \(1.0883\) & \(1.0873\) & \(1.0828\) & \(1.0920\) \\*
 & \(\mathcal R_\tau\) & \(\mathbf{2.41\!\times\!10^{-10}}\) & \(1.87\!\times\!10^{-9}\) & \(7.75\!\times\!10^{-9}\) & \(3.46\!\times\!10^{-6}\) & \(3.65\!\times\!10^{-9}\) & \(9.36\!\times\!10^{-10}\) & \(5.56\!\times\!10^{-5}\) \\*
 & time (s) & \(10.484\) & \(4.886\) & \(40.494\) & \(67.548\) & \(4.785\) & \(\mathbf{2.643}\) & \(28.944\) \\
\addlinespace[2pt]
\end{longtable}
\endgroup

{\color{black}
To assess the effect of inertia, we compare AI$^2$HAPA
with its no-inertia variant
(\(\bar\beta=0\)) on the same 80 instances, keeping all other settings
unchanged. Table~\ref{tab:sparse-controls} reports means over five
instances for each data set and problem size, using the metrics in
Table~\ref{tab:sparse-combined-means}. AI$^2$HAPA achieves shorter mean
running times and smaller mean proximal residuals in most
configurations, while attaining comparable mean final objective values.
}

\begingroup
\color{black}
\begin{table}[htbp]
\centering
\small
\setlength{\tabcolsep}{3pt}
\renewcommand{\arraystretch}{1.10}
\caption{AI$^2$HAPA with and without inertia for sparse recovery. Means over five instances per data set and problem size.}\label{tab:sparse-controls}
\begin{tabular}{@{}llrrrrrr@{}}
\toprule
\multirow{2}{*}{Data set} & \multirow{2}{*}{\((m,n)\)} & \multicolumn{3}{c}{With inertia} & \multicolumn{3}{c@{}}{Without inertia} \\
\cmidrule(lr){3-5}\cmidrule(l){6-8}
 & & obj & \(\mathcal R_\tau\) & time (s) & obj & \(\mathcal R_\tau\) & time (s) \\
\midrule
\multirow{4}{*}{\texttt{e2006tfidf}} & \((1000,1024)\) & \(1.0591\) & \(\mathbf{3.81\!\times\!10^{-9}}\) & \(\mathbf{14.186}\) & \(\mathbf{1.0590}\) & \(4.81\!\times\!10^{-9}\) & \(17.602\) \\
 & \((1000,2048)\) & \(1.0366\) & \(\mathbf{3.79\!\times\!10^{-9}}\) & \(\mathbf{16.803}\) & \(\mathbf{1.0362}\) & \(4.93\!\times\!10^{-9}\) & \(21.404\) \\
 & \((1024,1000)\) & \(1.0480\) & \(\mathbf{2.74\!\times\!10^{-9}}\) & \(\mathbf{6.371}\) & \(\mathbf{1.0476}\) & \(4.05\!\times\!10^{-9}\) & \(7.889\) \\
 & \((2048,1000)\) & \(1.0860\) & \(\mathbf{2.33\!\times\!10^{-9}}\) & \(6.698\) & \(\mathbf{1.0855}\) & \(3.03\!\times\!10^{-9}\) & \(\mathbf{6.439}\) \\
\midrule
\multirow{4}{*}{\texttt{news20}} & \((1000,1024)\) & \(\mathbf{1.0532}\) & \(\mathbf{3.28\!\times\!10^{-9}}\) & \(\mathbf{2.167}\) & \(1.0548\) & \(3.97\!\times\!10^{-9}\) & \(2.235\) \\
 & \((1000,2048)\) & \(1.0363\) & \(1.59\!\times\!10^{-9}\) & \(\mathbf{9.033}\) & \(\mathbf{1.0348}\) & \(\mathbf{1.01\!\times\!10^{-9}}\) & \(10.373\) \\
 & \((1024,1000)\) & \(1.0525\) & \(\mathbf{5.71\!\times\!10^{-9}}\) & \(3.242\) & \(\mathbf{1.0508}\) & \(6.16\!\times\!10^{-9}\) & \(\mathbf{2.782}\) \\
 & \((2048,1000)\) & \(1.0900\) & \(\mathbf{4.83\!\times\!10^{-9}}\) & \(\mathbf{2.011}\) & \(\mathbf{1.0896}\) & \(4.93\!\times\!10^{-9}\) & \(2.115\) \\
\midrule
\multirow{4}{*}{\texttt{sector}} & \((1000,1024)\) & \(\mathbf{1.0517}\) & \(3.33\!\times\!10^{-9}\) & \(\mathbf{4.214}\) & \(1.0518\) & \(\mathbf{3.26\!\times\!10^{-9}}\) & \(4.291\) \\
 & \((1000,2048)\) & \(\mathbf{1.0402}\) & \(\mathbf{3.05\!\times\!10^{-9}}\) & \(5.188\) & \(1.0403\) & \(4.25\!\times\!10^{-9}\) & \(\mathbf{5.096}\) \\
 & \((1024,1000)\) & \(1.0519\) & \(\mathbf{4.75\!\times\!10^{-9}}\) & \(\mathbf{4.742}\) & \(\mathbf{1.0517}\) & \(5.65\!\times\!10^{-9}\) & \(5.560\) \\
 & \((2048,1000)\) & \(1.0870\) & \(\mathbf{2.24\!\times\!10^{-9}}\) & \(\mathbf{3.950}\) & \(\mathbf{1.0867}\) & \(2.86\!\times\!10^{-9}\) & \(4.070\) \\
\midrule
\multirow{4}{*}{\texttt{TDT2}} & \((1000,1024)\) & \(1.0613\) & \(\mathbf{7.39\!\times\!10^{-10}}\) & \(\mathbf{1.628}\) & \(\mathbf{1.0609}\) & \(1.69\!\times\!10^{-9}\) & \(1.704\) \\
 & \((1000,2048)\) & \(1.0720\) & \(\mathbf{2.59\!\times\!10^{-9}}\) & \(\mathbf{2.272}\) & \(\mathbf{1.0639}\) & \(3.05\!\times\!10^{-9}\) & \(2.348\) \\
 & \((1024,1000)\) & \(1.0614\) & \(\mathbf{5.57\!\times\!10^{-10}}\) & \(\mathbf{1.712}\) & \(\mathbf{1.0588}\) & \(2.67\!\times\!10^{-9}\) & \(2.717\) \\
 & \((2048,1000)\) & \(1.0828\) & \(\mathbf{9.36\!\times\!10^{-10}}\) & \(\mathbf{2.643}\) & \(\mathbf{1.0824}\) & \(1.56\!\times\!10^{-9}\) & \(2.895\) \\
\bottomrule
\end{tabular}
\end{table}
\endgroup

\subsection{Robust Sharpe-Ratio-Type Minimization}
\label{subsec:sharpe_experiment}

We consider the robust Sharpe-ratio-type model under
scenario uncertainty studied in \cite{BotLiTao2025}:
\begin{equation}
\label{eq:sharpe-model}
 \min_{x\in\Delta_n}\quad
 F(x):=\frac{\max_{1\le i\le m_1}\{r_i-a_i^\top x\}}
                 {\max_{1\le j\le m_2}x^\top C_jx},
\end{equation}
where \(\Delta_n:=\{x\in\mathbb R^n:x\ge0,\ \mathbf1^\top x=1\}\),
\(a_i\in\mathbb R^n\), \(r_i>\|a_i\|_\infty\), and each
\(C_j\in\mathbb R^{n\times n}\) is symmetric positive definite.
This is an instance of \eqref{eq:main_problem} with
\(S=\Delta_n\), \(f=0\),
\(h(x)=\max_{1\le i\le m_1}\{r_i-a_i^\top x\}\), and
\(g_j(x)=x^\top C_jx\) for \(j=1,\ldots,m_2\).
The numerator and denominator are positive on the compact simplex,
so Assumption~\ref{ass:basic} holds.

The entries of each \(a_i\) are drawn independently and
uniformly from \([0,1]\), and the eigenvalues of each \(C_j\) are drawn
independently and uniformly from \([10^{-3},1+10^{-3}]\), as in
\cite[Section~8.3]{BotLiTao2025}.
The scalars \(r_i\) are chosen to satisfy \(r_i>\|a_i\|_\infty\).
The six problem sizes are
\[
\begin{aligned}
 (n,m_1,m_2)\in\{& (100,5,20),(100,20,5),(100,20,20),\\
                 & (400,20,10),(400,10,20),(400,20,20)\}.
\end{aligned}
\]
We compare HAPA and AI$^2$HAPA with DPA, PGSA-BE,
enhanced e-PSA, and Adaptive FSPS-NLS, all initialized at
\(x_0=\mathbf1/n\).

The surrogate subproblems solved by
AI$^2$HAPA, based on \eqref{eq:aii-inertial-model}, take the form
\begin{equation}
\label{eq:sharpe-inner-subproblem}
 \min_{y\in\Delta_n}\quad
 \max_{1\le i\le m_1}\{r_i-a_i^\top y\}
       -2\theta_k(C_jx_k)^\top y
       +\frac{\tau}{2}\|y-x_k-\beta v_k\|^2.
\end{equation}
Here \(\theta_k=F(x_k)\),
\(j\in\mathcal J_\eta(x_k)\), and \(\tau>0\).
HAPA corresponds to \(\beta=0\). PGSA-BE and enhanced e-PSA involve
subproblems of a similar form. The dual of
\eqref{eq:sharpe-inner-subproblem} is
\[
 \max_{p\in\Delta_{m_1}}\quad d_\tau(p):=r^\top p
 -(2\theta_k C_jx_k+A^\top p)^\top y(p)
 +\frac{\tau}{2}\|y(p)-x_k-\beta v_k\|^2,
\]
where \(r=(r_1,\ldots,r_{m_1})^\top\),
\(A=[a_1,\ldots,a_{m_1}]^\top\in\mathbb R^{m_1\times n}\),
\(\Delta_{m_1}\) is the
probability simplex in \(\mathbb R^{m_1}\), and
\[
{\color{black}
\begin{aligned}
 y(p)&:=\Pi_{\Delta_n}
       \left(x_k+\beta v_k+\frac{2\theta_k C_jx_k+A^\top p}{\tau}\right),\\
 \nabla d_\tau(p)&=r-Ay(p).
\end{aligned}
}
\]
We solve these subproblems by pairwise coordinate
ascent on their duals, using the primal--dual gap to control inner accuracy.
For HAPA, DPA, PGSA-BE, and enhanced e-PSA,
we approximate the required exact subproblem solutions using a
primal--dual gap tolerance of \(10^{-8}\). For AI$^2$HAPA, we use
\(\max\{c\epsilon_k,10^{-8}\}\).
HAPA and AI$^2$HAPA use
\((\epsilon_0,\epsilon,\eta,\gamma_\epsilon)=(0.1,10^{-6},10^{-4},4)\).
We set \(\tau=0.30\) for HAPA and
\((\tau_{\min},\gamma_\tau,\bar\beta,c)=(1,2,0.95,8)\) for AI$^2$HAPA.
For all methods, we terminate a run if
\(\|x_{k+1}-x_k\|/\|x_k\|<10^{-8}\), or if it reaches
500 outer iterations or 120 seconds.
For AI$^2$HAPA, the relative-step test excludes
tolerance-reduction steps that retain the current iterate instead of
accepting the computed subproblem solution.

Table~\ref{tab:sharpe-main} reports the mean final
objective values and running times over 50 instances per problem size.
Proximal residuals are evaluated at \(\tau=1\).
The mean proximal residual \(\mathcal R_1\) is below \(10^{-8}\) for every
method and problem size. AI$^2$HAPA achieves mean final objective values
comparable to the best reported values and shorter mean running
times than all other tested methods except Adaptive FSPS-NLS in
all six configurations. For \(n=400\), it attains the shortest mean
running time among all methods.

\begingroup
\color{black}
\begin{table}[H]
\centering
\small
\setlength{\tabcolsep}{2.4pt}
\renewcommand{\arraystretch}{1.03}
\caption{Computational results for robust Sharpe-ratio-type minimization.}\label{tab:sharpe-main}
\begin{tabular}{@{}ll*{6}{c}@{}}
\toprule
\((n,m_1,m_2)\) & Metric & DPA & \shortstack{PGSA\\-BE} & \shortstack{enhanced\\e-PSA} & HAPA & AI$^2$HAPA & \shortstack{Adaptive\\FSPS-NLS} \\
\midrule
\((100,5,20)\) & obj & \(1.3345\) & \(1.2386\) & \(1.2698\) & \(1.3040\) & \(1.2324\) & \(\boldsymbol{1.2259}\) \\*
 & time (s) & \(9.07\!\times\!10^{-3}\) & \(5.62\!\times\!10^{-3}\) & \(6.63\!\times\!10^{-3}\) & \(3.83\!\times\!10^{-3}\) & \(2.91\!\times\!10^{-3}\) & \(\boldsymbol{1.75\!\times\!10^{-3}}\) \\
\addlinespace[2pt]
\((100,20,5)\) & obj & \(1.8634\) & \(1.7861\) & \(1.8195\) & \(1.8212\) & \(1.7537\) & \(\boldsymbol{1.7266}\) \\*
 & time (s) & \(1.07\!\times\!10^{-2}\) & \(6.25\!\times\!10^{-3}\) & \(6.73\!\times\!10^{-3}\) & \(5.56\!\times\!10^{-3}\) & \(2.63\!\times\!10^{-3}\) & \(\boldsymbol{1.93\!\times\!10^{-3}}\) \\
\addlinespace[2pt]
\((100,20,20)\) & obj & \(1.7668\) & \(1.6331\) & \(\boldsymbol{1.6286}\) & \(1.7823\) & \(1.6398\) & \(1.6315\) \\*
 & time (s) & \(1.16\!\times\!10^{-2}\) & \(6.94\!\times\!10^{-3}\) & \(7.78\!\times\!10^{-3}\) & \(7.72\!\times\!10^{-3}\) & \(3.20\!\times\!10^{-3}\) & \(\boldsymbol{2.14\!\times\!10^{-3}}\) \\
\addlinespace[2pt]
\((400,20,10)\) & obj & \(1.8841\) & \(1.8686\) & \(1.8910\) & \(1.9023\) & \(1.8503\) & \(\boldsymbol{1.8425}\) \\*
 & time (s) & \(2.07\!\times\!10^{-2}\) & \(2.16\!\times\!10^{-2}\) & \(2.39\!\times\!10^{-2}\) & \(3.02\!\times\!10^{-2}\) & \(\boldsymbol{6.72\!\times\!10^{-3}}\) & \(7.18\!\times\!10^{-3}\) \\
\addlinespace[2pt]
\((400,10,20)\) & obj & \(1.9366\) & \(1.8463\) & \(1.8605\) & \(1.8949\) & \(1.7674\) & \(\boldsymbol{1.7584}\) \\*
 & time (s) & \(2.03\!\times\!10^{-2}\) & \(2.37\!\times\!10^{-2}\) & \(2.60\!\times\!10^{-2}\) & \(2.20\!\times\!10^{-2}\) & \(\boldsymbol{9.38\!\times\!10^{-3}}\) & \(1.10\!\times\!10^{-2}\) \\
\addlinespace[2pt]
\((400,20,20)\) & obj & \(1.9271\) & \(1.8543\) & \(1.8677\) & \(1.8999\) & \(\boldsymbol{1.8188}\) & \(1.8215\) \\*
 & time (s) & \(2.18\!\times\!10^{-2}\) & \(2.52\!\times\!10^{-2}\) & \(2.76\!\times\!10^{-2}\) & \(2.21\!\times\!10^{-2}\) & \(\boldsymbol{9.90\!\times\!10^{-3}}\) & \(1.14\!\times\!10^{-2}\) \\
\bottomrule
\end{tabular}
\end{table}
\endgroup

To assess the effects of inertia and adaptive inner accuracy, we compare
AI$^2$HAPA with two variants. The no-inertia
variant sets \(\bar\beta=0\), while the fixed-gap variant uses a constant
primal--dual gap tolerance of \(10^{-8}\) in place of
\(\max\{8\epsilon_k,10^{-8}\}\). All other settings are
unchanged. The three methods are rerun on the same 50 instances per
configuration.
Table~\ref{tab:sharpe-ablation} reports the mean final objective values
and running times. The mean proximal residual \(\mathcal R_1\) is below
\(10^{-8}\) for every variant and problem size. AI$^2$HAPA attains
the shortest mean running time in all six configurations. Its mean
final objective values are lower than those of the fixed-gap variant
and comparable to those of the no-inertia variant.

\begingroup
\color{black}
\begin{table}[H]
\centering
\small
\setlength{\tabcolsep}{5pt}
\renewcommand{\arraystretch}{1.03}
\caption{Effects of inertia and adaptive inner accuracy in AI$^2$HAPA
for robust Sharpe-ratio-type minimization.}\label{tab:sharpe-ablation}
\begin{tabular}{@{}llccc@{}}
\toprule
\((n,m_1,m_2)\) & Metric & AI$^2$HAPA & \shortstack{Without\\inertia} & \shortstack{Fixed inner\\gap} \\
\midrule
\((100,5,20)\) & obj & \(1.2324\) & \(\boldsymbol{1.2199}\) & \(1.2565\) \\*
 & time (s) & \(\boldsymbol{2.91\!\times\!10^{-3}}\) & \(3.23\!\times\!10^{-3}\) & \(4.15\!\times\!10^{-3}\) \\
\addlinespace[2pt]
\((100,20,5)\) & obj & \(1.7537\) & \(\boldsymbol{1.7451}\) & \(1.7967\) \\*
 & time (s) & \(\boldsymbol{2.73\!\times\!10^{-3}}\) & \(2.80\!\times\!10^{-3}\) & \(5.33\!\times\!10^{-3}\) \\
\addlinespace[2pt]
\((100,20,20)\) & obj & \(1.6398\) & \(\boldsymbol{1.6392}\) & \(1.6724\) \\*
 & time (s) & \(\boldsymbol{3.15\!\times\!10^{-3}}\) & \(3.50\!\times\!10^{-3}\) & \(5.67\!\times\!10^{-3}\) \\
\addlinespace[2pt]
\((400,20,10)\) & obj & \(1.8503\) & \(\boldsymbol{1.8497}\) & \(1.8894\) \\*
 & time (s) & \(\boldsymbol{6.51\!\times\!10^{-3}}\) & \(7.15\!\times\!10^{-3}\) & \(1.93\!\times\!10^{-2}\) \\
\addlinespace[2pt]
\((400,10,20)\) & obj & \(\boldsymbol{1.7674}\) & \(\boldsymbol{1.7674}\) & \(1.8753\) \\*
 & time (s) & \(\boldsymbol{9.31\!\times\!10^{-3}}\) & \(1.01\!\times\!10^{-2}\) & \(1.95\!\times\!10^{-2}\) \\
\addlinespace[2pt]
\((400,20,20)\) & obj & \(\boldsymbol{1.8188}\) & \(\boldsymbol{1.8188}\) & \(1.8932\) \\*
 & time (s) & \(\boldsymbol{9.50\!\times\!10^{-3}}\) & \(1.02\!\times\!10^{-2}\) & \(2.38\!\times\!10^{-2}\) \\
\bottomrule
\end{tabular}
\end{table}
\endgroup

\section{Conclusions}
\label{sec:conclusion}

In this paper, we studied nonsmooth fractional programs whose
denominators are pointwise maxima of finitely many continuously
differentiable weakly convex functions.
We characterized \(d\)-stationarity through optimality
conditions for all active denominator components and introduced notions of
approximate \(d\)-stationarity based on surrogate gaps and proximal residuals.
We proposed HAPA and its adaptive inexact inertial extension, AI$^2$HAPA.
Under the stated assumptions and inner accuracy requirements, we established
finite termination for positive target tolerances and complexity bounds on
outer iterations and calls to the inner solver. For infinite runs with
\(\epsilon=0\), we proved that every accumulation point of the subsequence
of iterates at tolerance-reduction steps is \(d\)-stationary.
Numerical experiments on sparse recovery and robust
Sharpe-ratio-type problems demonstrate the effectiveness and efficiency
of the proposed algorithms.
Future work includes extending the framework to denominators
defined by suprema over infinite index sets and deriving total complexity
bounds that account for the cost of inexact subproblem solves.

\bibliographystyle{plain}
\bibliography{references}

\end{document}